\documentclass[11pt,reqno]{amsart}
\usepackage[T1]{fontenc}
\usepackage[english]{babel}
\usepackage{lmodern,microtype,mathtools,amssymb,amsthm}
\usepackage[euler-digits]{eulervm}
\usepackage[mathcal]{euscript}
\usepackage[margin=1.1in]{geometry}
\usepackage{xcolor}
\definecolor{deepblue}{RGB}{30,78,140}
\definecolor{midblue}{RGB}{52,120,190}
\definecolor{urlpurple}{RGB}{120,81,169}
\usepackage{hyperref}
\hypersetup{colorlinks=true, linkcolor=deepblue, citecolor=midblue, urlcolor=urlpurple,
  pdftitle={Local Stability in Infinitary Real-Valued Logic}, pdfauthor={Jose Iovino and Franklin D. Tall}}
\usepackage[capitalise]{cleveref}
\usepackage{enumitem}
\usepackage{array,booktabs,longtable}
\newtheoremstyle{rudin}{\topsep}{\topsep}{\itshape}{}{\bfseries}{.}{ }{\thmname{#1}\thmnumber{ #2}\thmnote{ (#3)}}
\newtheoremstyle{rudindef}{\topsep}{\topsep}{\upshape}{}{\bfseries}{.}{ }{\thmname{#1}\thmnumber{ #2}\thmnote{ (#3)}}
\theoremstyle{rudin}
\newtheorem{theorem}{Theorem}[section]
\newtheorem{keytheorem}[theorem]{Theorem}
\newtheorem{proposition}[theorem]{Proposition}
\newtheorem{lemma}[theorem]{Lemma}
\newtheorem{corollary}[theorem]{Corollary}
\newtheorem*{theoremA}{Theorem A}
\newtheorem*{theoremB}{Theorem B}
\makeatletter\newcommand{\lettertarget}[2]{\phantomsection\def\@currentlabel{#1}\label{#2}}\makeatother
\theoremstyle{rudindef}
\newtheorem{definition}[theorem]{Definition}
\newtheorem{example}[theorem]{Example}
\newtheorem{remark}[theorem]{Remark}
\crefname{keytheorem}{Theorem}{Theorems}
\Crefname{keytheorem}{Theorem}{Theorems}
\crefname{keytheorem}{Theorem}{Theorems}
\Crefname{keytheorem}{Theorem}{Theorems}
\newcommand{\RR}{\mathbb R}
\newcommand{\QQ}{\mathbb Q}
\newcommand{\NN}{\mathbb N}
\newcommand{\frag}{\mathcal F}
\newcommand{\Loo}{L_{\omega_1\omega}}
\newcommand{\LR}{L_{\omega_1\omega}(\RR)}
\newcommand{\symb}[1]{\mathtt{#1}}
\newcommand{\unity}{\symb{1}}
\newcommand{\Slt}{\mathrel{\symb{<}}}
\newcommand{\join}{\mathop{\bigvee}}
\newcommand{\meet}{\mathop{\bigwedge}}
\newcommand{\tp}{\operatorname{t}}
\newcommand{\tps}{\operatorname{t}^*}
\newcommand{\Rx}{R_x}
\newcommand{\Ry}{R_y}
\newcommand{\eleq}{\preceq_{\frag}}
\newcommand{\rw}{\rho}
\newcommand{\cm}{\kappa}
\newcommand{\ind}{\mathrel{\vcenter{\offinterlineskip\halign{\hfil$##$\hfil\cr\mid\cr\noalign{\kern-0.45ex}\smile\cr}}}}
\newcommand{\anc}[3]{\mathrel{{}^{#1}\mkern-8mu\underset{#3}{\ind}\mkern-8mu{}^{#2}}}
\title[Local stability in infinitary real-valued logic]{Local Stability in Infinitary Real-Valued Logic}
\author{Jos\'e Iovino}
\address{Department of Mathematics, The University of Texas at San Antonio, San Antonio, TX 78249, USA}
\email{jose.iovino@utsa.edu}
\author{Franklin D. Tall}
\address{Department of Mathematics, University of Toronto, Toronto, ON M5S 2E4, Canada}
\email{f.tall@utoronto.ca}
\thanks{The second author was supported by NSERC Grant RGPIN-2023-03420.}
\thanks{This version: January 2, 2027. The most recent version of this paper is available at \url{https://utsa-quantum-math.github.io/resources/local-stability-infinitary-logic/}; it may supersede the version deposited on arXiv.}
\date{January 2, 2027}
\begin{document}
\begin{abstract}
We extend the theory of local stability to infinitary real-valued logic, Keisler's real-valued model theory with countable joins, where some limits of types go unrealized.
Over a countable model and for a countable fragment of the logic, we call a formula stable when iterated limits of its values commute along realized limits of types, and prove stability equivalent to the absence of the order property with realized limits, to the existence of a unique separately continuous extension to the realized types, and to the definability of every realized type by a formula of the logic that is continuous on the realized types and compatible with their limits.
The definitions are explicit and canonical: the upper limit of the instances along any approximating sequence from the model, with no separability hypothesis for the uniform metric, even when a stable formula has continuum many uniformly separated realized types.
The key idea is a double limit criterion along arbitrary prescribed sets of limits, in which a failure of exchange produces an instance of the order property converging to the two prescribed limits at which exchange fails.
For relational vocabularies the spaces of realized types are analytic, and even under stability no further regularity holds: every analytic set of binary sequences containing those with finitely many ones is the space of realized types of a stable formula, non-Borel sets included.
A characterization of stability by free approximations, inspired by Harnik and Harrington, recovers the canonical value of a pair of realized types even when no joint realization takes that value.
\end{abstract}
\maketitle
\setcounter{tocdepth}{1}
\tableofcontents
\pagestyle{plain}

\section*{Introduction}

We prove that stable formulas of the logic $\LR$, the infinitary extension of Keisler's model theory of real-valued structures~\cite{Keisler,ADI}, have canonical definitions of their realized local types over countable models.
The types are those realized in elementary extensions for a fixed countable fragment; since the logic lies beyond the reach of the compactness theorem, some pointwise limits of types are not realized.
Along every sequence of elements of the model approximating a realized type, the values of the instances converge at every realized dual type; the limit does not depend on the sequence, and it is continuous on the realized dual types.
The upper limit of the instances defines it, even when the type admits no uniform approximation by finite combinations of instances.

The order of the natural numbers shows what changes without compactness.
In first-order logic the formula $x<y$ is unstable on the natural numbers: along $a_m=m$ and $b_n=n$ the iterated limits disagree, and an elementary extension realizes the type of an element above every natural number.
In $\LR$ a single sentence says that every element has only finitely many predecessors.
In a fragment that contains this sentence and the conditions described in \cref{ex:N}, the only realized local types of the order are those of the natural numbers themselves.
The usual double limit condition still fails on the natural numbers, but the two orders of taking limits agree whenever both limiting local types are realized in the chosen fragment.

The logic $\LR$ interprets predicate symbols by bounded real-valued functions and function symbols by arbitrary functions; it has no equality and no metric, and its predicates do not obey any moduli of uniform continuity.
Its countable joins express properties that first-order logic, two-valued or continuous, cannot express, as the preceding example shows; more are given in \cref{sec:expressive}.
In first-order logic, two-valued or continuous, a formula $\varphi(x,y)$ is stable precisely when any one (equivalently, all) of the following conditions holds~\cite{Shelah,BYU}.
\begin{enumerate}[label=\textup{(\roman*)}]
\item The formula $\varphi$ does not have the order property.
\item In every model, iterated limits of the values of $\varphi$ along sequences of elements commute.
\item Over every model, $\varphi$ extends to a function on the product of its spaces of types that is continuous in each variable.
\item Every type of $\varphi$ over every model is definable.
\item Over every countable model (every separable model, in continuous logic), for a countable vocabulary, the space of types of $\varphi$ is separable for the uniform metric, and is countable when $\varphi$ is two-valued.
\end{enumerate}
The standard proofs of these characterizations rest on compactness, which realizes every limit of types and makes the spaces of types compact.

Let a countable fragment $\frag$ of $\LR$, a countable structure $M$ and a formula $\varphi(x,y)$ of $\frag$ be given, and call $\varphi$ \emph{stable over $M$} when the iterated limits of the values of $\varphi$ on $M$ commute along every pair of limits of types realized in elementary extensions of $M$, which is the generic double limit condition of \cref{def:gdl}.
Our principal result is the following.

\begin{theoremA}
\lettertarget{A}{thm:A}%
The stability of $\varphi$ over $M$ is equivalent to each of the following conditions.
\begin{enumerate}[label=\textup{(\arabic*)}]
\item The formula $\varphi$ does not have the order property with realized limits of types (\cref{thm:ladder,thm:logic}).
\item The formula $\varphi$ extends to a function on the product of its spaces of realized types that is continuous in each variable (\cref{thm:extension}).
\item Each realized type of $\varphi$ extends to a continuous function on the realized types of the dual kind, in a manner compatible with limits (\cref{thm:onesided}).
\item Each realized type of $\varphi$ is definable by a formula of the logic that induces a continuous function on the realized types and is compatible with limits. For the type of an element $c$, such a definition is
\[
 \psi_c(y)=\meet_{n<\omega}\join_{k\geq n}\varphi(a_k,y),
\]
where $(a_k)_{k<\omega}$ is any sequence of elements of $M$ whose types converge to the type of $c$ (\cref{thm:logic}).
\end{enumerate}
\end{theoremA}

The definitions do not require separability for the uniform metric, so definability is obtained directly even when the realized types include continuum many uniformly separated points.
When $\frag$ consists of first-order formulas, every limit of types is realized, and Theorem~\ref{thm:A} recovers the equivalence of stability and definability for formulas stable in a model, due to Ben Yaacov and Pillay~\cite{BenYaacov,Pillay}.
In $\LR$ canonical definability extends beyond the two finitary features of the classical theory: a stable formula may have continuum many realized types at mutual uniform distance~$2$ (\cref{ex:manylogic}), and definability by uniform limits of finite combinations of instances becomes a property of individual types, characterized exactly by continuous extension to all limits of the dual types (\cref{prop:finite}).

Earlier work on stability without compactness establishes different results under different hypotheses.
Shelah studied stability and the order property for single models and for sets of formulas of infinitary languages, through the number of types~\cite{Shelah72}, and his theory of finite diagrams restricts attention to the types realized in the models of a class, developing stability globally, inside a homogeneous model~\cite{Shelah70}.
Grossberg and Lessmann localized the order property in frameworks without compactness, among them a single fixed model and classes of models where compactness fails, and proved, for such classes, that a type is stable exactly when it lacks the order property; their methods count types, and, as they observe, definability of types is not available in these frameworks~\cite{GL00}.
The present setting is, moreover, neither the two-valued setting of these works nor the metric setting of continuous first-order logic~\cite{BYU}.
Theorem~\ref{thm:A} gives explicit definitions of realized types in this logic, well defined on the realized dual types and compatible with limits, even for types that admit no uniform approximation by finite combinations of instances.

Theorem~\ref{thm:A} follows from approximation by elements of $M$ (\cref{lem:approx}) and from a double limit criterion for prescribed limits, Theorem~\ref{thm:B}, which we prove directly for bounded functions on products of countable sets.
The criterion belongs to $C_p$-theory, the study of spaces of continuous functions with the topology of pointwise convergence, which Arhangel'skii and his school built into a major branch of general topology~\cite{ArhBook,Tkachuk} and of which Grothendieck's double limit criterion of 1952 is one of the sources.
The idea of its proof is simple: the exchange of limits forces every sequence of rows approximating a prescribed limit of rows to give the same value at each prescribed limit of columns (\cref{thm:limit}), and approximating each term of a convergent sequence of prescribed limits of columns by an actual column then gives continuity in that variable (\cref{thm:extension}).
Neither step uses any regularity of the prescribed sets, so Theorem~\ref{thm:B} does not impose any closedness, completeness or definability assumption on them; the compact closures of the rows and of the columns remain in the background, and the hypotheses range only over pairs of prescribed limits.
When the exchange fails, a diagonal extraction produces a ladder whose rows and columns converge to the two prescribed limits at which it fails (\cref{thm:ladder}); this control of the endpoints is why the ordinary ladder criterion cannot be applied verbatim.

\begin{theoremB}
\lettertarget{B}{thm:B}%
Let $A$ and $B$ be nonempty countable sets, let $\varphi$ be a bounded real-valued function on $A\times B$, let $P$ be a set of pointwise limits of rows $\varphi(a,\cdot)$, $a\in A$, that contains the rows, and let $Q$ be a set of pointwise limits of columns $\varphi(\cdot,b)$, $b\in B$, that contains the columns.
The following conditions are equivalent:
\begin{enumerate}[label=\textup{(\arabic*)}]
\item iterated limits of $\varphi$ along ultrafilters agree whenever the limits of the rows and of the columns along which they are taken belong to $P$ and to $Q$;
\item there is no ladder for $\varphi$, in the sense of \cref{def:ladder}, whose rows converge to a point of $P$ and whose columns converge to a point of $Q$;
\item the function $\varphi$ extends to a function on $P\times Q$ that is continuous in each variable;
\item every point $p$ of $P$ extends to a single continuous function on $Q$ whose value at each point $q$ of $Q$ is the limit of $q(a_m)$ along $\mathcal U$, for every sequence $(a_m)_{m<\omega}$ in $A$ and every ultrafilter $\mathcal U$ on $\omega$ along which the rows of the sequence converge to $p$.
\end{enumerate}
When these conditions hold, the extension in~(3) is unique.
\end{theoremB}

When $P$ and $Q$ comprise all limits, Theorem~\ref{thm:B} contains Grothendieck's double limit criterion~\cite{Grothendieck} for countable sets; when they comprise the realized types, it yields Theorem~\ref{thm:A}.
The two cases lie far apart: in the fragment described above, the formula $x<y$ is stable over the natural numbers, yet it admits no extension to the compact spaces of all limits of types that is continuous in each variable, so the extension of Theorem~\ref{thm:A} lives on the realized types alone and is not the restriction of an extension in Grothendieck's sense.

The realized types are described by model existence.
Aubone, Due\~nez and Iovino proved that the spaces of Henkin types of countable fragments of $\LR$ are \v{C}ech-complete and that the logic enjoys a model existence theorem~\cite{ADI}.
For relational vocabularies, this theorem presents the realized types as a continuous image of a Polish space, hence as an analytic set (\cref{thm:henkin}), the local real-valued counterpart of Morley's observation that the types realized in the countable models of a sentence of $\Loo$ form an analytic set~\cite{Morley}.
This bound is exact even under stability: every analytic set of binary patterns that contains the patterns taking the value $1$ at only finitely many coordinates is the space of realized types of a stable formula (\cref{prop:analytic}), and a non-Borel such set exists.
A criterion restricted to closed or Borel sets would therefore not apply in general, whereas Theorem~\ref{thm:B} works for arbitrary sets containing the rows and the columns.

For relational vocabularies the realized types are either separable for the uniform metric or contain a perfect set of types at mutual uniform distances bounded away from zero (\cref{prop:dichotomy}), and the Henkin parametrization gives more: with or without stability, the local types of a comeager set of Henkin types are uniform limits of rows (\cref{prop:genericrows}), and under stability the generic value is jointly continuous along entire strips of Henkin types (\cref{cor:henkin}).

Joint realization separates further from stability.
For a stable formula in first-order logic, any realized type and realized dual type over a model have a joint realization with the value that the definition of the type prescribes (\cref{prop:freepairs}).
In $\LR$ two constructions show otherwise.
In \cref{prop:meet} both local type spaces are compact, every local limit is realized, and the designated pair of types is realized together, yet every joint realization takes a value different from the generic one; unrealized limits therefore play no role in this construction.
In \cref{prop:nomeet} the kernel extends jointly continuously to the compact spaces of all local limits, yet two individually realized types are never realized together in an elementary extension.
Stability of a formula, compactness of its local type spaces and joint realization are therefore distinct conditions.
Harnik and Harrington characterized stability by an abstract independence relation, written with Makkai's symbol $\ind$, satisfying axioms that include invariance, monotonicity, symmetry, existence, stationarity over models, finite character and local character, and they proved that these axioms determine the relation as nonforking~\cite{HH84}.
Kim and Pillay obtained the corresponding characterization of simple theories~\cite{KP97}.
Inspired by their characterization, we characterize local stability in $\LR$ by a relation of free approximation by elements of $M$ that satisfies monotonicity, existence and stationarity, and whose limiting value satisfies a base condition and finite character in each variable; we prove that this limiting value is the generic value (\cref{thm:independence}).
The relation itself need not be unique or symmetric, but its limiting value is unique: it is the generic value, which is thus recovered in both examples, even for types with no joint realization.

The expressive power of $\LR$ is nowhere more striking than in analysis.
Casazza, Due\~nez and Iovino proved that the norms of Tsirelson's space and of Schlumprecht's space cannot be defined in first-order continuous logic from the approximants of their inductive constructions, in the structures considered there~\cite{CDI}.\footnote{The papers of Hamel and Tall that extended these nondefinability results to other logics, among them countable fragments of continuous $\Loo$ (\href{https://arxiv.org/abs/2004.06537}{arXiv:2004.06537} and \href{https://arxiv.org/abs/2109.14513}{arXiv:2109.14513}), have been withdrawn.}
In $\LR$ the upper limit of the approximants defines the norm, on the closed unit ball, of every Banach space whose norm is the pointwise limit of approximating seminorms dominated by a multiple of the norm (\cref{prop:approximants}).
This includes the spaces of Tsirelson and Schlumprecht, the higher-order Tsirelson spaces~\cite{ArgyrosTodorcevic}, and the space of Argyros and Haydon, the first infinite-dimensional Banach space on which every bounded operator is a scalar multiple of the identity plus a compact operator~\cite{ArgyrosHaydon}, whose norm is the countable join of the seminorms of the finite stages of its construction (\cref{ex:AH}).
The norms and the definitions in~(4) share their syntactic form but not their mathematical work: the convergence of the approximants to the norm is given, whereas the convergence of the instances to a canonical value is what the exchange of limits establishes.
Agreement with a type on the model does not suffice for a definition, since the cut of the rational numbers at $\sqrt2$ is definable on the model although the order is unstable (\cref{ex:Q}), and neither does continuity on the realized types without compatibility with limits (\cref{ex:Nfo}).

\subsection*{Organization of the paper}
In \cref{sec:expressive} we recall the logic and its expressive power, and in \cref{sec:henkin} we present the realized types through model existence.
\Cref{sec:firstcountable} gives the $C_p$-theoretic background, Theorem~\ref{thm:B} is proved in \cref{sec:relative}, and Theorem~\ref{thm:A} is derived from it in \cref{sec:logic}.
\Cref{sec:examples,sec:finite} show why the definitions must be compatible with limits and treat the features of the classical theory that rest on compactness, together with the realization of analytic sets.
\Cref{sec:independence} treats free approximations and joint realization, and \cref{sec:conclusions,sec:problems} compare the theory with the classical one and gather open problems.

\section{Countable joins define what first-order logic cannot}\label{sec:expressive}

The interest of $\LR$ lies in the expressive power of its countable joins.
In this section we recall real-valued infinitary logic, the infinitary extension of Keisler's model theory of general real-valued structures~\cite{Keisler,ADI}.
In the spirit of Keisler's book on infinitary logic~\cite{Keisler1971}, we then exhibit three definitions by countable joins that lie beyond the reach of first-order logic: the norms of the most intricate Banach spaces, defined from their approximants; the cuts of the rational numbers; and the finiteness of sets of predecessors.

The structures interpret function symbols by arbitrary functions and predicate symbols by bounded real-valued functions, and the language has no equality symbol.
Every formula $\theta$ carries a syntactic bound $r_\theta$, which bounds the values of $\theta$ in every structure and is fixed by the formation rules, rather than recalculated from the range of $\theta$ in a particular structure.
An atomic formula inherits the prescribed bound of its predicate symbol, and the unity symbol $\unity$ has value and bound $1$.
Rational scalar multiplication multiplies the bound by the absolute value of the scalar, addition adds bounds, and binary maximum $\vee$ takes the larger bound; suprema over variables preserve bounds, and minimum and infimum are derived by negation.
A countable join $\join_n\theta_n$, interpreted as the pointwise supremum, is admitted when the formulas share a finite tuple of free variables and $\sup_n r_{\theta_n}$ is finite, and this supremum is the bound of the join; countable meets obey the same rule.

A \emph{countable fragment} $\frag$ is a countable set of formulas of $\LR$ that contains the atomic formulas and the formula $\unity$ and is closed under subformulas, under the finitary connectives, under suprema over variables, and under substitution of variables for variables, with bound variables renamed when necessary to avoid capture.
Every sort of every structure is assumed to be nonempty.
For a structure $M$, a formula $\theta(\bar u)$ and a tuple $\bar e$ of elements of $M$ of the length of $\bar u$, we write $\theta^M(\bar e)$, or $\theta(\bar e)$, for the value of $\theta$ at $\bar e$.
A structure $N$ is an \emph{elementary extension of $M$ for $\frag$}, written $M\eleq N$, if $M$ is a substructure of $N$ and $\theta^N(\bar e)=\theta^M(\bar e)$ for every formula $\theta(\bar u)$ of $\frag$ and every tuple $\bar e$ of elements of $M$, the empty tuple included.

Among the Banach spaces of modern analysis, the most intricate are produced by inductive constructions, in which the norm is the limit of a sequence of approximating norms.
Tsirelson's space, the first infinite-dimensional Banach space found to contain no copy of $c_0$ or of $\ell_p$, arises in this way, and so do Schlumprecht's space, the higher-order Tsirelson spaces and the space of Argyros and Haydon, on which every bounded operator is a scalar multiple of the identity plus a compact operator~\cite{ArgyrosHaydon}.
Casazza, Due\~nez and Iovino proved that the Tsirelson and Schlumprecht norms admit no first-order definitions from their approximants in the structures considered there~\cite{CDI}.
Their proofs combine estimates on nonuniform convergence with local stability theory.
In $\LR$, a single formula defines every such norm on the closed unit ball from its approximants.

\begin{proposition}[Norms given by approximants]\label{prop:approximants}
Let $V$ be a real vector space, let $|||\cdot|||$ be a norm on $V$, and let $(\|\cdot\|_k)_{k<\omega}$ be seminorms on $V$ that converge pointwise to $|||\cdot|||$ and satisfy $\|x\|_k\leq C|||x|||$ for some real number $C\geq1$ and all $k$ and $x$.
Let the vocabulary consist of unary predicate symbols $\symb{N}_k$, for $k<\omega$, with a priori bound $C$, and let the structure whose universe is the closed unit ball of $(V,|||\cdot|||)$ interpret $\symb{N}_k$ by $\|\cdot\|_k$.
Then the quantifier-free formula
\[
 \nu(x)=\meet_{n<\omega}\join_{k\geq n}\symb{N}_k(x)
\]
of $\LR$ satisfies $\nu(x)=|||x|||$ for every $x$ in the closed unit ball.
\end{proposition}

\begin{proof}
The interpretation respects the a priori bounds, since $\|x\|_k\leq C|||x|||\leq C$ on the closed unit ball.
The atomic formulas $\symb{N}_k(x)$ share the free variable $x$ and the a priori bound $C$, so the joins $\join_{k\geq n}\symb{N}_k(x)$ and their meet are formulas, and the value of $\nu$ at $x$ is $\inf_n\sup_{k\geq n}\|x\|_k$, the upper limit of a convergent sequence, which is its limit $|||x|||$.
\end{proof}

For Tsirelson's space, Schlumprecht's space and the higher-order Tsirelson spaces, the approximants of the inductive construction increase to the norm; hence $C=1$, and the formula may be taken to be the single join $\join_k\symb{N}_k(x)$.
The formula $\nu$ has the form of the definitions of types in \cref{thm:logic}: an upper limit of formulas that share an a priori bound.

\begin{example}[The space of Argyros and Haydon]\label{ex:AH}
The space of Argyros and Haydon is a Bourgain--Delbaen space: a closed subspace $X$ of $\ell_\infty(\Gamma)$, with the supremum norm, where $\Gamma$ is the union of an increasing sequence $\Gamma_1\subseteq\Gamma_2\subseteq\cdots$ of finite sets, the stages of the construction~\cite[Section~3]{ArgyrosHaydon}.
The seminorms $\|x\|_k=\max_{\gamma\in\Gamma_k}|x(\gamma)|$ increase to the norm of $X$, which gives $C=1$ in \cref{prop:approximants}.
The single join $\join_k\symb{N}_k(x)$ therefore defines the norm of $X$ on the closed unit ball, from the approximants given by the stages of the construction.
\end{example}

The countable joins reach into the theory of orders as well.
On the rational numbers every cut whose upper part is nonempty and has no least element is defined by a countable join of instances of the order (see \cref{ex:Q}), whereas, by the o-minimality of the rational order, the subsets of the rational numbers that are first-order definable with parameters are finite unions of intervals with rational or infinite endpoints.
On the natural numbers a single sentence states that every element has finitely many predecessors (see \cref{ex:N}), whereas, by compactness, every first-order theory with an infinite linearly ordered model in which every element has finitely many predecessors also has a model with an element above infinitely many others.

The same expressive power shapes the theory of stability.
A larger fragment can exclude the realization of a limit of types that an elementary extension realizes for the first-order fragment, as \cref{ex:N,ex:Nfo} will show: the limit of the values of a countable join need not be the supremum of the limits of the values of its members.
A theory of stability for the logic must therefore single out the limits that are realized, and in \cref{sec:henkin} we describe these limits through model existence.

\section{Model existence takes the place of compactness}\label{sec:henkin}

In first-order logic compactness realizes every limit of types, and the types over a model form a compact space.
In $\LR$ the realized types are described instead by the model existence theorem.
In this section we fix the setting of the rest of the paper, define the local types realized in elementary extensions of a countable structure, and show that the types of elements of the structure approximate them.
For relational vocabularies we then identify the realized types with the images of the Henkin types of Aubone, Due\~nez and Iovino~\cite{ADI}, from which the model existence theorem builds its models, and we conclude that the realized types form an analytic set.

For the rest of the paper, let a countable vocabulary, a countable fragment $\frag$, a countable structure $M$, and a formula $\varphi(x,y)$ of $\frag$ be given, where $x$ and $y$ are finite tuples of variables, and write $r=r_\varphi$.
An element corresponding to $x$ or to $y$ is accordingly a tuple of elements of the appropriate sorts, and $M_x$ and $M_y$ denote the corresponding sets of tuples from $M$.
An element of an elementary extension is always understood together with the extension in which the element lies.

\begin{definition}\label{def:local}
For an element $c$ of an elementary extension $N$ of $M$ for $\frag$, the \emph{$\varphi$-type} of $c$ over $M$, in $N$, is the function $\tp(c)\colon M_y\to[-r,r]$ given by $\tp(c)(b)=\varphi^N(c,b)$, and, for an element $d$ of an elementary extension $N$, the \emph{$\varphi^*$-type} of $d$ over $M$ is the function $\tps(d)\colon M_x\to[-r,r]$ given by $\tps(d)(a)=\varphi^N(a,d)$.
The set $\Rx$ of \emph{realized $\varphi$-types} consists of the functions $\tp(c)$, and the set $\Ry$ of \emph{realized $\varphi^*$-types} consists of the functions $\tps(d)$, for elements $c$ and $d$ of elementary extensions of $M$ for $\frag$.
\end{definition}

\begin{lemma}\label{lem:approx}
Let $c$ be an element of an elementary extension $N$ of $M$ for $\frag$.
Then there is a sequence $(a_k)_{k<\omega}$ in $M_x$ such that $\varphi(a_k,b)\to\varphi(c,b)$ for every $b\in M_y$.
\end{lemma}

\begin{proof}
Enumerate $M_y$ as $(e_i)_{i<\omega}$, with repetitions if $M_y$ is finite, let $a_0$ be any element of $M_x$, and let a positive integer $k$ be given.
Choose rational numbers $t_i$ with $|t_i-\varphi(c,e_i)|<1/(2k)$ for $i<k$, and let
\[
 \theta(x,y_0,\dots,y_{k-1})=\bigwedge_{i<k}\Bigl(\tfrac1k\unity-\bigl|\varphi(x,y_i)-t_i\unity\bigr|\Bigr),
\]
where $|\chi|$ abbreviates $\chi\vee(-\chi)$.
The formulas $\theta$ and $\sup_x\theta$ belong to $\frag$, by the closure properties of $\frag$.
The value of $\theta^N$ at $(c,e_0,\dots,e_{k-1})$ is at least $1/(2k)$, so $(\sup_x\theta)^N(e_0,\dots,e_{k-1})>0$, and elementarity gives $(\sup_x\theta)^M(e_0,\dots,e_{k-1})>0$.
Hence there is $a_k\in M_x$ with $|\varphi(a_k,e_i)-\varphi(c,e_i)|<3/(2k)$ for $i<k$.
Every $b\in M_y$ is some $e_i$, so $\varphi(a_k,b)\to\varphi(c,b)$ for every $b\in M_y$.
\end{proof}

The downward L\"owenheim--Skolem property of countable fragments, which we prove for relational vocabularies, is used below and in \cref{sec:finite}.

\begin{lemma}\label{lem:ls}
Let the vocabulary be relational, let $N$ be a structure, and let $A$ be a countable subset of $N$.
Then there is a countable structure $M$ with $A\subseteq M$ and $M\eleq N$.
\end{lemma}

\begin{proof}
Build countable sets $A=A_0\subseteq A_1\subseteq\cdots$ as follows: given $A_j$, for every formula $\sup_u\theta(u,\bar v)$ of $\frag$, every tuple $\bar e$ of elements of $A_j$ and every rational number $t$ smaller than $(\sup_u\theta)^N(\bar e)$, add to $A_{j+1}$ an element $u_0$ of $N$ with $\theta^N(u_0,\bar e)>t$.
Let $M$ be the substructure of $N$ whose universe is the union of the sets $A_j$, which is countable because $\frag$ is countable.
Every sort of $M$ is nonempty, by the witnesses for the formulas $\sup_u\unity$.
By induction on the formulas of $\frag$, every formula has the same values in $M$ and in $N$ at tuples of $M$: atomic formulas agree because $M$ is a substructure, the connectives and the countable joins are computed pointwise, and for a supremum over a variable the elements added in the construction give $(\sup_u\theta)^M(\bar e)\geq(\sup_u\theta)^N(\bar e)$, while the reverse inequality is clear.
\end{proof}

For the rest of this section the vocabulary is relational, as in the examples of \cref{sec:examples,sec:finite}.

Let $V_M$ be the vocabulary expanded by a constant for every element of $M$, and let $C$ be a set of new constants that contains countably many constants of every sort, among them a tuple $e_x$ of distinct constants of the sorts of $x$ and a tuple $e_y$ of distinct constants of the sorts of $y$.
Let $\frag_{M,C}$ be the set of sentences obtained from the formulas of $\frag$ by substituting constants of $V_M$ and of $C$ for the free variables.
The set $\frag_{M,C}$ is countable, and the closure properties of $\frag$ give the closure properties of $\frag_{M,C}$ that the results of Aubone, Due\~nez and Iovino quoted below require.
Let a sentence of $\frag_{M,C}$ be given, and let $\eta(\bar u)$, with free variables $\bar u$, be a subformula of the formula from which the sentence comes.
Every sentence $\eta(\bar e)$ obtained by substituting constants $\bar e$ of the appropriate sorts belongs to $\frag_{M,C}$.
In particular, for every sentence $\sup_u\theta(u)$ of $\frag_{M,C}$ and every constant $e$ of the sort of $u$, the sentence $\theta(e)$ belongs to $\frag_{M,C}$.
The set $\frag_{M,C}$ is also closed under the connectives, with variables renamed apart.
A \emph{formal type} assigns to every sentence $\theta$ of $\frag_{M,C}$ a value in $[-r_\theta,r_\theta]$, and the formal types form the compact metrizable space $\prod_{\theta\in\frag_{M,C}}[-r_\theta,r_\theta]$.
A \emph{Henkin type} is a formal type that satisfies the recursive equations for the connectives, for the countable joins and meets, and for the suprema over variables, where the supremum over a variable is taken over the constants of the required sort~\cite{ADI}.
Let $H$ be the set of Henkin types $h$ that satisfy the \emph{elementary diagram} of $M$, that is, $\theta(\bar a)^h=\theta^M(\bar a)$ for every formula $\theta(\bar u)$ of $\frag$ and every tuple $\bar a$ of elements of $M$, where $\bar a$ also denotes the tuple of the constants of the elements.
Define $\pi_x(h)\colon M_y\to[-r,r]$ and $\pi_y(h)\colon M_x\to[-r,r]$ by
\[
 \pi_x(h)(b)=\varphi(e_x,b)^h,
 \qquad
 \pi_y(h)(a)=\varphi(a,e_y)^h.
\]

We use two results of Aubone, Due\~nez and Iovino~\cite{ADI} (see also~\cite[Proposition~5.1]{SWPolish}).
The first, their Henkin realization lemma, says that every Henkin type $h$ is realized by a term structure: the elements of the structure are the closed terms, which for a relational vocabulary are the constants, and every sentence of $\frag_{M,C}$ takes in the structure the value assigned to it by $h$.
The second concerns the topology of the Henkin types: the set of Henkin types that satisfy a countable set of strict conditions is a $G_\delta$ subset of the space of formal types.
Since this space is compact and metrizable, such a set is Polish~\cite[Theorem~3.11]{Kechris}.
The elementary diagram of $M$ is a countable set of closed conditions, each of which is equivalent to a countable set of strict conditions, so $H$ is such a set and is Polish.

\begin{keytheorem}[Realized types and Henkin types]\label{thm:henkin}
Suppose that the vocabulary is relational.
Then $\Rx=\pi_x(H)$ and $\Ry=\pi_y(H)$, and the maps $\pi_x\colon H\to[-r,r]^{M_y}$ and $\pi_y\colon H\to[-r,r]^{M_x}$ are continuous.
Consequently, the sets $\Rx$ and $\Ry$ are analytic subsets of the compact metrizable spaces $[-r,r]^{M_y}$ and $[-r,r]^{M_x}$.
\end{keytheorem}

\begin{proof}
The coordinates of $\pi_x(h)$ are coordinates of $h$, so $\pi_x$ is continuous into the product $[-r,r]^{M_y}$.

Let $h\in H$ be given, and let $N$ be the reduct to the original vocabulary of the term structure that realizes $h$, in which the constant of an element of $M$ is identified with that element.
The sorts of $N$ are nonempty, since $C$ contains constants of every sort.
For tuples $\bar a$ of elements of $M$, the atomic formulas have the values that the elementary diagram prescribes, so $M$ is a substructure of $N$.
For such tuples every formula $\theta(\bar u)$ of $\frag$ satisfies $\theta^N(\bar a)=\theta(\bar a)^h=\theta^M(\bar a)$; thus $M\eleq N$.
The element $c$ of $N$ named by $e_x$ satisfies $\varphi^N(c,b)=\varphi(e_x,b)^h=\pi_x(h)(b)$, so $\pi_x(h)=\tp(c)\in\Rx$.

Conversely, let $c$ be an element of an elementary extension $N$ of $M$ for $\frag$.
By \cref{lem:ls}, there is a countable structure $N'$ with $M\cup\{c\}\subseteq N'$ and $N'\eleq N$, and then $M\eleq N'$.
Choose an assignment of elements of $N'$ to the constants of $C$, sort by sort, that is onto $N'$ and assigns $c$ to $e_x$, and let $h$ assign to every sentence of $\frag_{M,C}$ the value of the sentence in $N'$ under this assignment.
The recursive equations hold because values in a structure obey them, and the equations for the suprema over variables hold because every element of $N'$ is named by a constant.
The elementary diagram of $M$ holds because $M\eleq N'$, so $h\in H$, and $\pi_x(h)(b)=\varphi^{N'}(c,b)=\tp(c)(b)$.
The statements for the variable $y$ are proved in the same way, and a continuous image of a Polish space in a Polish space is analytic.
\end{proof}

\begin{remark}\label{rem:consistency}
\Cref{thm:henkin} is the form that the model existence theorem takes for local types: a local type is realized exactly when the elementary diagram of $M$, together with the conditions that prescribe the local type, is satisfied by a Henkin type.
In Keisler's treatment of infinitary logic, the same role is played by consistency properties~\cite{Keisler1971}.
Through \cref{thm:henkin}, genericity in the sense of \cref{def:gdl} below is expressed by the space of Henkin types, an object built from the syntax, although the proofs of \cref{sec:logic} work directly with the realizing elements.
\end{remark}

The realized types are thus prescribed limits in the compact spaces of all limits of types, and the question of stability becomes a question about iterated limits taken along prescribed limits alone.
In \cref{sec:firstcountable,sec:relative} we answer the question in a setting from which logic is absent.

\section{Arhangel'skii's theorem reduces relative compactness to countable sets}\label{sec:firstcountable}

Grothendieck's criterion demands the exchange of iterated limits along all sequences of points of a compact space.
Arhangel'skii's $C_p$-theory characterizes relative compactness in spaces of real-valued continuous functions whose domains reach far beyond the compact spaces, and among its results is his theorem on spaces of countable tightness.
In this section we cast the theorem as a double limit criterion that admits only the points to which sequences converge along ultrafilters.
Logic does not enter, and neither do the countable sets of the later sections.

For a topological space $Z$ and a real number $r\geq0$, we regard sets of functions from $Z$ to $[-r,r]$ as subspaces of the compact Hausdorff space $[-r,r]^Z$, with the product topology, the topology of pointwise convergence.
We write $C_p(Z)$ for the space of continuous real-valued functions on $Z$ with the topology of pointwise convergence.
For a sequence $(f_n)_{n<\omega}$ of functions from $Z$ to $[-r,r]$ and an ultrafilter $\mathcal U$ on $\omega$, the limit $\lim_{n\to\mathcal U}f_n$ exists in $[-r,r]^Z$ and is computed pointwise.
A space $Z$ has \emph{countable tightness} when every point in the closure of a subset $S$ of $Z$ lies in the closure of a countable subset of $S$.
First-countable spaces, metrizable spaces among them, have countable tightness, and so do hereditarily separable spaces.
A point $z$ of $Z$ lies in the closure of the set of terms of a sequence $(z_m)_{m<\omega}$ in $Z$ exactly when the sequence converges to $z$ along some ultrafilter on $\omega$.
If $z$ lies in the closure, the sets $\{m<\omega:z_m\in O\}$, for the neighborhoods $O$ of $z$, are nonempty and closed under finite intersections, and every ultrafilter that contains them all will serve.

\begin{keytheorem}[Arhangel'skii's theorem as a double limit criterion]\label{thm:firstcountable}
Let $Z$ be a space of countable tightness, let $r\geq0$ be a real number, and let $\mathcal A$ be a set of continuous functions from $Z$ to $[-r,r]$.
The following conditions are equivalent:
\begin{enumerate}[label=\textup{(\alph*)}]
\item for all sequences $(f_n)_{n<\omega}$ in $\mathcal A$ and $(z_m)_{m<\omega}$ in $Z$, all ultrafilters $\mathcal U$ and $\mathcal V$ on $\omega$, and every point $z$ of $Z$ to which $(z_m)_{m<\omega}$ converges along $\mathcal V$,
\[
 \lim_{n\to\mathcal U}\lim_{m\to\mathcal V}f_n(z_m)=\lim_{m\to\mathcal V}\lim_{n\to\mathcal U}f_n(z_m);
\]
\item for every sequence $(f_n)_{n<\omega}$ in $\mathcal A$ and every ultrafilter $\mathcal U$ on $\omega$, the function $\lim_{n\to\mathcal U}f_n$ is continuous;
\item every function in the closure of $\mathcal A$ in $[-r,r]^Z$ is continuous, that is, $\mathcal A$ is relatively compact in $C_p(Z)$.
\end{enumerate}
\end{keytheorem}

\begin{proof}
Suppose~(b), let sequences, ultrafilters and a point $z$ be as in~(a), and let $g=\lim_{n\to\mathcal U}f_n$, which is continuous.
Each $f_n$ is continuous, so $\lim_{m\to\mathcal V}f_n(z_m)=f_n(z)$, and the left side of~(a) is $\lim_{n\to\mathcal U}f_n(z)=g(z)$.
The right side is $\lim_{m\to\mathcal V}g(z_m)=g(z)$, by continuity of $g$.

Suppose that~(b) fails, and let $(f_n)_{n<\omega}$ and $\mathcal U$ be such that $g=\lim_{n\to\mathcal U}f_n$ is discontinuous, at a point $z$ say.
Then there is $\epsilon>0$ such that $z$ lies in the closure of the set of points $z'$ with $|g(z')-g(z)|>\epsilon$.
By countable tightness, $z$ lies in the closure of a countable subset of this set, which is nonempty because its closure contains $z$.
Enumerate the countable subset as a sequence $(z_m)_{m<\omega}$, repetitions allowed, and let $\mathcal V$ be an ultrafilter on $\omega$ along which the sequence converges to $z$.
As in the first paragraph, the left side of~(a) is $g(z)$, while the right side is $\lim_{m\to\mathcal V}g(z_m)$, which differs from $g(z)$ by at least $\epsilon$, so~(a) fails.

Condition~(c) implies~(b), since every limit of a sequence from $\mathcal A$ along an ultrafilter is in the closure of $\mathcal A$ in $[-r,r]^Z$.
Suppose~(b), let $f$ be in the closure of $\mathcal A$ in $[-r,r]^Z$, and suppose that $f$ is discontinuous at a point $z$ of $Z$.
As in the preceding paragraph, there are $\epsilon>0$ and a countable set $D$ of points $z'$ with $|f(z')-f(z)|>\epsilon$ such that $z$ lies in the closure of $D$.
The set $Z_0=\{z\}\cup D$ is countable, so the restriction of $f$ to $Z_0$ is in the closure of the restrictions of the members of $\mathcal A$ in the metrizable space $[-r,r]^{Z_0}$.
Hence there are $f_n\in\mathcal A$ whose restrictions to $Z_0$ converge to the restriction of $f$.
For a nonprincipal ultrafilter $\mathcal U$, the function $g=\lim_{n\to\mathcal U}f_n$ is continuous by~(b), and $g=f$ on $Z_0$.
Continuity of $g$ at $z$ yields a point $z'$ of $D$ with $|g(z')-g(z)|<\epsilon$, that is, with $|f(z')-f(z)|<\epsilon$, contrary to the choice of $D$.
Hence $f$ is continuous.
The closure of $\mathcal A$ in $[-r,r]^Z$ is then a compact subset of $C_p(Z)$, which is~(c).
Conversely, a compact subset of $C_p(Z)$ containing $\mathcal A$ is closed in the Hausdorff space $\RR^Z$ and contains the closure of $\mathcal A$ in $[-r,r]^Z$, since $[-r,r]^Z$ is closed in $\RR^Z$.
\end{proof}

The implication from~(b) to~(c) is an instance of a theorem of Arhangel'skii: every space $Z$ of countable tightness is \emph{weakly Grothendieck}~\cite{Arh98}, that is, every set of continuous functions on $Z$ whose infinite subsets have limit points in $C_p(Z)$ has compact closure in $C_p(Z)$.
Tall gives a short proof and a comprehensive discussion~\cite{TallTightness}.
Condition~(b) asserts this property of $\mathcal A$ in a strong form, since a limit along a nonprincipal ultrafilter of a sequence of distinct members of $\mathcal A$ is a limit point of the set of terms of the sequence.
The proof above gives the implication directly.
Condition~(a) restricts the double limit condition to the points to which sequences converge along ultrafilters.
For a compact space $Z$ of countable tightness, every sequence of points converges along every ultrafilter, and condition~(a) is the double limit condition along all sequences, as in Grothendieck's criterion~\cite{Grothendieck}.
Double limits along restricted families of sequences go back to Pryce~\cite{Pryce} and to K\"onig and Kuhn~\cite{KonigKuhn}.
The contribution of \cref{thm:firstcountable} is the double limit condition~(a), which we develop into Theorem~\ref{thm:B} in the next section.

In the next section we consider a bounded function on the product of two countable sets, with sets of limits of its rows and of its columns prescribed in advance.
The one-sided criterion proved there (\cref{thm:onesided}) is the counterpart, for prescribed limits, of the continuity of limit functions in \cref{thm:firstcountable}: the iterated limits along the prescribed limits can be exchanged exactly when each prescribed limit of rows determines a single continuous function on the prescribed limits of columns, the same for every sequence of rows and every ultrafilter along which the rows converge to it.
The exchange condition for the prescribed limits suffices to construct the unique separately continuous extension (\cref{thm:limit,thm:extension,thm:onesided}).

\section{Prescribed limits govern the exchange of iterated limits}\label{sec:relative}

Within this $C_p$-theoretic setting, we now prescribe the limits themselves.
In this section we prove Theorem~\ref{thm:B}, which characterizes the exchange of iterated limits along prescribed limits, for a bounded function on the product of two countable sets.

In this section, and in the parts of \cref{sec:finite} that do not mention logic, let nonempty countable sets $A$ and $B$, a real number $r\geq0$, and a function $\varphi\colon A\times B\to[-r,r]$ be given.
In \cref{sec:logic} these letters are specialized to the formula fixed in \cref{sec:henkin}.
For $a\in A$, the \emph{row} of $a$ is the function $\rw_a\colon B\to[-r,r]$ given by $\rw_a(b)=\varphi(a,b)$, and, for $b\in B$, the \emph{column} of $b$ is the function $\cm_b\colon A\to[-r,r]$ given by $\cm_b(a)=\varphi(a,b)$.
Let $X$ be the closure of the set of rows in the product $[-r,r]^B$, and let $Y$ be the closure of the set of columns in the product $[-r,r]^A$, with the product topologies.
The sets $A$ and $B$ are countable, so the spaces $X$ and $Y$ are compact and metrizable, and we fix metrics $d_X$ and $d_Y$ for their topologies.
Every point of $X$ is the limit of a sequence of rows, and every point of $Y$ is the limit of a sequence of columns.
The \emph{uniform metrics} are $\delta_X(p,p')=\sup_{b\in B}|p(b)-p'(b)|$ on $X$ and $\delta_Y(q,q')=\sup_{a\in A}|q(a)-q'(a)|$ on $Y$.
For a sequence $(s_m)_{m<\omega}$ of real numbers, or of points of $X$ or of $Y$, and an ultrafilter $\mathcal U$ on $\omega$, we write $\lim_{m\to\mathcal U}s_m$ for the limit along $\mathcal U$; limits in $X$ and in $Y$ along ultrafilters exist by compactness of the product spaces and are computed pointwise.

\begin{definition}\label{def:admissible}
Sets $P\subseteq X$ and $Q\subseteq Y$ of \emph{admissible limits} are sets that contain all rows and all columns, respectively.
\end{definition}

\begin{definition}\label{def:exchange}
Let sets $P$ and $Q$ of admissible limits be given.
The \emph{exchange condition} for $(P,Q)$ holds if
\[
 \lim_{m\to\mathcal U}q(a_m)=\lim_{n\to\mathcal V}p(b_n)
\]
for all sequences $(a_m)_{m<\omega}$ in $A$ and $(b_n)_{n<\omega}$ in $B$ and all ultrafilters $\mathcal U$ and $\mathcal V$ on $\omega$ such that $p=\lim_{m\to\mathcal U}\rw_{a_m}$ belongs to $P$ and $q=\lim_{n\to\mathcal V}\cm_{b_n}$ belongs to $Q$.
\end{definition}

Since $q(a_m)=\lim_{n\to\mathcal V}\varphi(a_m,b_n)$ and $p(b_n)=\lim_{m\to\mathcal U}\varphi(a_m,b_n)$, the exchange condition says that the iterated limits $\lim_{m\to\mathcal U}\lim_{n\to\mathcal V}\varphi(a_m,b_n)$ and $\lim_{n\to\mathcal V}\lim_{m\to\mathcal U}\varphi(a_m,b_n)$ agree whenever the limits of the rows and of the columns are admissible.
For $P=X$ and $Q=Y$, the exchange condition is Grothendieck's double limit condition in the ultrafilter form of Ben Yaacov~\cite{BenYaacov}.
If $\mathcal U$ is principal, at $m_0$ say, then $p=\rw_{a_{m_0}}$, and both limits equal $q(a_{m_0})$.
The same holds when $\mathcal V$ is principal, so only nonprincipal ultrafilters matter.

\begin{definition}\label{def:ladder}
Let sets $P$ and $Q$ of admissible limits be given.
An \emph{admissible ladder} consists of sequences $(a_m)_{m<\omega}$ in $A$ and $(b_n)_{n<\omega}$ in $B$ and real numbers $t<t'$ such that the rows $\rw_{a_m}$ converge in $X$ to a point of $P$, the columns $\cm_{b_n}$ converge in $Y$ to a point of $Q$, and either
\begin{enumerate}[label=\textup{(\roman*)}]
\item $\varphi(a_m,b_n)\leq t$ for $m<n$ and $\varphi(a_m,b_n)\geq t'$ for $m\geq n$, or
\item $\varphi(a_m,b_n)\geq t'$ for $m<n$ and $\varphi(a_m,b_n)\leq t$ for $m\geq n$.
\end{enumerate}
\end{definition}

For $P=X$ and $Q=Y$, every ladder in the usual sense, that is, sequences and real numbers $t<t'$ with the pattern~(i) or~(ii) but with no requirement of convergence, yields an admissible ladder: the ladder can be restricted to one subsequence of indices, used for both sequences, along which the rows and the columns converge in the compact metrizable spaces $X$ and $Y$, and the restriction keeps the pattern of the ladder.

\begin{keytheorem}[Ladders]\label{thm:ladder}
Let sets $P$ and $Q$ of admissible limits be given.
The exchange condition for $(P,Q)$ holds if and only if there is no admissible ladder.
\end{keytheorem}

\begin{proof}
Suppose that an admissible ladder in case~(i) is given, with limits $p\in P$ and $q\in Q$.
A convergent sequence converges to the same point along every nonprincipal ultrafilter, so $p=\lim_{m\to\mathcal U}\rw_{a_m}$ and $q=\lim_{n\to\mathcal V}\cm_{b_n}$ for all nonprincipal ultrafilters $\mathcal U$ and $\mathcal V$.
For each $m$, the value $q(a_m)$ is the limit of $\varphi(a_m,b_n)$ as $n\to\infty$, which is at most $t$; thus $\lim_{m\to\mathcal U}q(a_m)\leq t$.
For each $n$, the value $p(b_n)$ is the limit of $\varphi(a_m,b_n)$ as $m\to\infty$, which is at least $t'$, so $\lim_{n\to\mathcal V}p(b_n)\geq t'$.
Hence the exchange condition fails.
Case~(ii) is symmetric.

Conversely, suppose that the exchange condition fails, and let sequences, ultrafilters and limits $p\in P$ and $q\in Q$ be as in \cref{def:exchange}, with $\alpha=\lim_{m\to\mathcal U}q(a_m)$ different from $\beta=\lim_{n\to\mathcal V}p(b_n)$.
By the remark after \cref{def:exchange}, both ultrafilters are nonprincipal.
Suppose that $\alpha<\beta$, and choose real numbers $t_-<t<t'<t_+$ with $\alpha<t_-$ and $t_+<\beta$.
Enumerate $B$ as $(e_k)_{k<\omega}$ and $A$ as $(e'_k)_{k<\omega}$, with repetitions if necessary.
We construct recursively indices $n_0<n_1<\cdots$ and $m_0<m_1<\cdots$, in the order $n_0,m_0,n_1,m_1,\dots$, that satisfy the following conditions for every $j<\omega$:
\begin{enumerate}[label=\textup{(L\arabic*)}]
\item $p(b_{n_j})>t_+$ and $q(a_{m_j})<t_-$;
\item $\varphi(a_{m_i},b_{n_j})<t$ for every $i<j$;
\item $\varphi(a_{m_j},b_{n_i})>t'$ for every $i\leq j$;
\item $|\cm_{b_{n_j}}(e'_k)-q(e'_k)|<1/(j+1)$ and $|\rw_{a_{m_j}}(e_k)-p(e_k)|<1/(j+1)$ for every $k\leq j$.
\end{enumerate}
At the stage of $n_j$, the indices $n$ that satisfy the conditions imposed on $n_j$ by (L1), (L2) and~(L4) form a set in $\mathcal V$, since $\lim_{n\to\mathcal V}p(b_n)=\beta>t_+$, since $\lim_{n\to\mathcal V}\varphi(a_{m_i},b_n)=q(a_{m_i})<t_-$ for $i<j$ by~(L1), and since $q=\lim_{n\to\mathcal V}\cm_{b_n}$.
At the stage of $m_j$, the indices $m$ that satisfy the conditions imposed on $m_j$ by (L1), (L3) and~(L4) form a set in $\mathcal U$ for the same reasons, since $\lim_{m\to\mathcal U}\varphi(a_m,b_{n_i})=p(b_{n_i})>t_+$ for $i\leq j$ by~(L1).
Both sets are infinite, because the ultrafilters are nonprincipal, and we can choose an index larger than those already chosen.
By (L2) and~(L3), we have $\varphi(a_{m_i},b_{n_j})<t$ for $i<j$ and $\varphi(a_{m_i},b_{n_j})>t'$ for $i\geq j$; by~(L4), the rows $\rw_{a_{m_i}}$ converge to $p$, and the columns $\cm_{b_{n_j}}$ converge to $q$.
The sequences $(a_{m_i})_{i<\omega}$ and $(b_{n_j})_{j<\omega}$ therefore form an admissible ladder in case~(i).
If $\alpha>\beta$, the same construction, with the inequalities reversed, gives case~(ii).
\end{proof}

The proof applies to arbitrary sets $P$ and $Q$ of admissible limits, because the extraction keeps the two limits $p$ and $q$.
At each stage the ultrafilters supply indices at which the ladder inequalities hold and at which the rows or the columns approximate $p$ or $q$ on finitely many points.
The extracted rows therefore converge to $p$ and the extracted columns to $q$, so the ladder is admissible.
When the exchange condition holds, the next theorem gives each pair of prescribed limits a common value, independent of the approximating sequences, which defines the separately continuous extension.

\begin{keytheorem}[The limit function]\label{thm:limit}
Let $P$ and $Q$ be sets of admissible limits for which the exchange condition for $(P,Q)$ holds, and fix $p\in P$ and $q\in Q$.
Then, for all sequences $(a_k)_{k<\omega}$ in $A$ with $\rw_{a_k}\to p$ and $(b_n)_{n<\omega}$ in $B$ with $\cm_{b_n}\to q$, the limits $\lim_kq(a_k)$ and $\lim_np(b_n)$ exist and are equal, and the common value $D(p,q)$ does not depend on the sequences.
Moreover:
\begin{enumerate}[label=\textup{(\arabic*)}]
\item $D(\rw_a,q)=q(a)$ and $D(p,\cm_b)=p(b)$ for $a\in A$ and $b\in B$;
\item $D(p,q)=\inf_n\sup_{k\geq n}q(a_k)$ for every sequence $(a_k)_{k<\omega}$ in $A$ with $\rw_{a_k}\to p$;
\item $|D(p,q)-D(p,q')|\leq\delta_Y(q,q')$ and $|D(p,q)-D(p',q)|\leq\delta_X(p,p')$ for $p,p'\in P$ and $q,q'\in Q$.
\end{enumerate}
\end{keytheorem}

\begin{proof}
For all nonprincipal ultrafilters $\mathcal U$ and $\mathcal V$, the exchange condition gives $\lim_{k\to\mathcal U}q(a_k)=\lim_{n\to\mathcal V}p(b_n)$.
The left side does not depend on $\mathcal V$ and the right side does not depend on $\mathcal U$, so all limits of the bounded sequences $(q(a_k))_{k<\omega}$ and $(p(b_n))_{n<\omega}$ along nonprincipal ultrafilters have one common value $L$.
Every cluster point of a bounded sequence is the limit of the sequence along some nonprincipal ultrafilter; thus both sequences converge to $L$.
If $(a'_k)_{k<\omega}$ is another sequence with $\rw_{a'_k}\to p$, then the same argument with the same sequence $(b_n)_{n<\omega}$ gives $\lim_kq(a'_k)=\lim_np(b_n)=L$, and likewise for another sequence of columns, so $L$ does not depend on the sequences.
Part~(1) follows from the constant sequences, part~(2) holds because the upper limit of a convergent sequence is the limit, and part~(3) follows from $|q(a_k)-q'(a_k)|\leq\delta_Y(q,q')$ and from $|p(b_n)-p'(b_n)|\leq\delta_X(p,p')$ by passage to the limit.
\end{proof}

\begin{keytheorem}[Separately continuous extension]\label{thm:extension}
Let sets $P$ and $Q$ of admissible limits be given.
The exchange condition for $(P,Q)$ holds if and only if there is a function $F\colon P\times Q\to[-r,r]$ that is continuous in each variable, for the topologies of $P$ and $Q$ as subspaces of $X$ and $Y$, and satisfies $F(\rw_a,\cm_b)=\varphi(a,b)$ for $a\in A$ and $b\in B$.
In that case $F$ is unique, and $F=D$.
\end{keytheorem}

\begin{proof}
Suppose that the exchange condition holds, and let $F=D$, which extends $\varphi$ by \cref{thm:limit}-(1).
Fix $p\in P$, and let $(q_j)_{j<\omega}$ converge to $q$ in $Q$.
For each $j$, choose a sequence of columns converging to $q_j$.
By \cref{thm:limit}, the values of $p$ along the sequence converge to $D(p,q_j)$; thus there is $b_j\in B$ with $d_Y(\cm_{b_j},q_j)<1/(j+1)$ and $|p(b_j)-D(p,q_j)|<1/(j+1)$.
Then $\cm_{b_j}\to q$, so $p(b_j)\to D(p,q)$ by \cref{thm:limit}, and therefore $D(p,q_j)\to D(p,q)$.
Thus $D(p,\cdot)$ is continuous on the metrizable space $Q$, and the symmetric argument shows that $D(\cdot,q)$ is continuous on $P$.

Conversely, let $F$ be as in the statement.
For $a\in A$ and $q\in Q$, let $(b_n)_{n<\omega}$ be a sequence with $\cm_{b_n}\to q$.
Continuity of $F(\rw_a,\cdot)$ gives $F(\rw_a,q)=\lim_n\varphi(a,b_n)=q(a)$.
Symmetrically, $F(p,\cm_b)=p(b)$ for $p\in P$ and $b\in B$.
Now let sequences, ultrafilters and limits $p\in P$ and $q\in Q$ be as in \cref{def:exchange}.
The rows $\rw_{a_m}$ converge to $p$ along $\mathcal U$, and $F(\cdot,q)$ is continuous on $P$, so $\lim_{m\to\mathcal U}q(a_m)=\lim_{m\to\mathcal U}F(\rw_{a_m},q)=F(p,q)$, and, in the same way, $\lim_{n\to\mathcal V}p(b_n)=\lim_{n\to\mathcal V}F(p,\cm_{b_n})=F(p,q)$.
The two limits are equal; thus the exchange condition holds.
Finally, for $p\in P$, $q\in Q$ and a sequence $(a_k)_{k<\omega}$ with $\rw_{a_k}\to p$, continuity of $F(\cdot,q)$ gives $F(p,q)=\lim_kF(\rw_{a_k},q)=\lim_kq(a_k)=D(p,q)$.
\end{proof}

The next criterion is one-sided in the sense of Grothendieck, since it concerns only the limits of rows, evaluated at the admissible limits of columns.

\begin{keytheorem}[One-sided criterion]\label{thm:onesided}
Let sets $P$ and $Q$ of admissible limits be given.
The exchange condition for $(P,Q)$ holds if and only if, for every $p\in P$, there is a continuous function $G_p\colon Q\to[-r,r]$ such that
\[
 \lim_{m\to\mathcal U}q(a_m)=G_p(q)
\]
for every sequence $(a_m)_{m<\omega}$ in $A$, every ultrafilter $\mathcal U$ on $\omega$ with $\lim_{m\to\mathcal U}\rw_{a_m}=p$, and every $q\in Q$.
In that case $G_p=D(p,\cdot)$.
\end{keytheorem}

\begin{proof}
If the exchange condition holds, let $G_p=D(p,\cdot)$, which is continuous by \cref{thm:extension}.
For $(a_m)_{m<\omega}$, $\mathcal U$ and $q$ as in the statement, and for a sequence $(b_n)_{n<\omega}$ with $\cm_{b_n}\to q$, the exchange condition and \cref{thm:limit} give $\lim_{m\to\mathcal U}q(a_m)=\lim_np(b_n)=D(p,q)$.
Conversely, let the functions $G_p$ be given.
Fix $p\in P$, choose a sequence $(a_m)_{m<\omega}$ in $A$ with $\rw_{a_m}\to p$, and let $\mathcal U$ be a nonprincipal ultrafilter on $\omega$; then $\lim_{m\to\mathcal U}\rw_{a_m}=p$.
For $b\in B$, the column $\cm_b$ belongs to $Q$, and taking $q=\cm_b$ gives $G_p(\cm_b)=\lim_{m\to\mathcal U}\varphi(a_m,b)=p(b)$.
For sequences, ultrafilters and limits $p$ and $q$ as in \cref{def:exchange}, the hypothesis gives $\lim_{m\to\mathcal U}q(a_m)=G_p(q)$, and continuity of $G_p$ on $Q$ gives $\lim_{n\to\mathcal V}p(b_n)=\lim_{n\to\mathcal V}G_p(\cm_{b_n})=G_p(q)$.
The last assertion follows from the first half of the proof and from the uniqueness of the limits.
\end{proof}

The function $G_p$ is required to give the limits of rows at every admissible limit of columns, and not only to extend the function $b\mapsto p(b)$ continuously from the columns.
The weaker requirement, even imposed on both sides, does not imply the exchange condition.

\begin{example}[The half graph]\label{ex:halfgraph}
Let $A=B=\NN$, and let $\varphi(m,n)$ be $1$ if $m<n$ and $-1$ otherwise.
The rows converge to the constant function $p_\infty=-1$ on $B$, and the columns converge to the constant function $q_\infty=1$ on $A$.
The space $X$ consists of the rows and $p_\infty$, the space $Y$ consists of the columns and $q_\infty$, and the rows and the columns are isolated points.
Let $P=X$ and $Q=Y$.
Every point of $X$ extends continuously from the columns to $Y$: the row $\rw_m$ by the evaluation $q\mapsto q(m)$, and $p_\infty$ by the constant $-1$.
Symmetrically, every point of $Y$ extends continuously from the rows to $X$.
The exchange condition nevertheless fails, since $q_\infty(m)=1$ for every $m$ and $p_\infty(n)=-1$ for every $n$.
The function required by \cref{thm:onesided} for $p_\infty$ would take the value $-1$ at the columns, hence at $q_\infty$ by continuity, and the value $\lim_mq_\infty(m)=1$ at $q_\infty$.
\end{example}

\section{Stability is the definability of realized types}\label{sec:logic}

The two strands of the argument now meet: the realized types of \cref{sec:henkin} supply the prescribed limits, and Theorem~\ref{thm:B} supplies the criterion.
In this section we prove Theorem~\ref{thm:A}.

We apply the results of \cref{sec:relative} with $A=M_x$ and $B=M_y$, the sets of tuples of elements of $M$ of the lengths of $x$ and of $y$, and with the restriction of $\varphi$ to $A\times B$; we use the same setting in \cref{sec:finite}.
For $a\in M_x$ and $b\in M_y$, the types $\tp(a)$ and $\tps(b)$, computed in $M$, are then the row $\rw_a$ and the column $\cm_b$.
By \cref{lem:approx}, the realized types lie in the closures $X$ and $Y$ of the rows and of the columns, and they contain the rows and the columns, which are the types of elements of $M$, realized in $M$ itself.
Hence $\Rx$ and $\Ry$ are sets of admissible limits.

\begin{definition}\label{def:gdl}
The formula $\varphi$ satisfies the \emph{generic double limit condition} over $M$ if the exchange condition for $(\Rx,\Ry)$ holds, and $\varphi$ has the \emph{generic order property} over $M$ if there is an admissible ladder for $(\Rx,\Ry)$.
\end{definition}

In terms of elements, the generic double limit condition says that $\lim_{m\to\mathcal U}\varphi(a_m,d)=\lim_{n\to\mathcal V}\varphi(c,b_n)$ whenever $c$ realizes the limit of the types $\tp(a_m)$ along $\mathcal U$ and $d$ realizes the limit of the types $\tps(b_n)$ along $\mathcal V$, since $\varphi(a_m,d)=\tps(d)(a_m)$ and $\varphi(c,b_n)=\tp(c)(b_n)$.
The value $\varphi(c,d)$ for elements of different extensions is never used.

When $\varphi$ satisfies the generic double limit condition over $M$, \cref{thm:limit} applies with $P=\Rx$ and $Q=\Ry$, and we call $D(p,q)$ the \emph{generic value} of $\varphi$ at $(p,q)$: the limit of $q(a_k)$ along any sequence $(a_k)_{k<\omega}$ in $M_x$ whose rows converge to $p$, and of $p(b_n)$ along any sequence $(b_n)_{n<\omega}$ in $M_y$ whose columns converge to $q$.

A \emph{formula in the instances} is a formula of $\LR$, in the vocabulary expanded by constants for the elements of $M$, built from the formula $\unity$ and from instances $\varphi(a,y)$, with $a\in M_x$, by the connectives of the logic, countable joins and meets included, without quantifiers.
The value of such a formula $\theta$ at an element $d$ of an elementary extension depends only on the values $\varphi(a,d)$, so $\theta$ induces a function $\tilde\theta$ on $\Ry$ with $\tilde\theta(\tps(d))=\theta(d)$.
A realized $\varphi$-type $p$ is \emph{generically definable} if there is a formula $\theta$ in the instances such that $\tilde\theta$ is continuous on $\Ry$ and $\lim_{m\to\mathcal U}\varphi(a_m,d)=\theta(d)$ for every sequence $(a_m)_{m<\omega}$ in $M_x$, every ultrafilter $\mathcal U$ with $\lim_{m\to\mathcal U}\tp(a_m)=p$, and every element $d$ of an elementary extension.
Such a formula $\theta$ is called a \emph{definition} of $p$.

\begin{keytheorem}[Stability and definability of realized types]\label{thm:logic}
The following conditions are equivalent:
\begin{enumerate}[label=\textup{(\arabic*)}]
\item the formula $\varphi$ satisfies the generic double limit condition over $M$;
\item the formula $\varphi$ does not have the generic order property over $M$;
\item every realized $\varphi$-type over $M$ is generically definable.
\end{enumerate}
In that case, for every element $c$ of an elementary extension and every sequence $(a_k)_{k<\omega}$ in $M_x$ with $\varphi(a_k,b)\to\varphi(c,b)$ for every $b\in M_y$, the formula
\[
 \psi_c(y)=\meet_{n<\omega}\join_{k\geq n}\varphi(a_k,y)
\]
is a definition of $\tp(c)$: the formula takes the value $\varphi(c,b)$ at every $b\in M_y$ and the value $D(\tp(c),\tps(d))$ at every element $d$ of an elementary extension, and every definition $\theta$ of $\tp(c)$ satisfies $\tilde\theta=D(\tp(c),\cdot)$.
\end{keytheorem}

\begin{proof}
Conditions~(1) and~(2) are equivalent by \cref{thm:ladder}.
The formulas $\varphi(a_k,y)$ have a priori bound $r$, so the joins $\join_{k\geq n}\varphi(a_k,y)$ and their meet are formulas in the instances, and the value of $\psi_c$ at $d$ is $\inf_n\sup_{k\geq n}\tps(d)(a_k)$.
If~(1) holds, then, by \cref{thm:limit}, this value is $D(\tp(c),\tps(d))$, which is $\varphi(c,b)$ for $d=b\in M_y$.
The induced function $D(\tp(c),\cdot)$ is continuous on $\Ry$ by \cref{thm:extension}, and \cref{thm:onesided} gives $\lim_{m\to\mathcal U}\varphi(a_m,d)=D(\tp(c),\tps(d))=\psi_c(d)$ whenever $\lim_{m\to\mathcal U}\tp(a_m)=\tp(c)$.
Hence $\psi_c$ is a definition, and~(3) holds.
If~(3) holds, the functions $\tilde\theta$ induced by the definitions satisfy the hypothesis of \cref{thm:onesided} for $(\Rx,\Ry)$, so~(1) holds, and \cref{thm:onesided} gives $\tilde\theta=D(\tp(c),\cdot)$.
\end{proof}

For elements $c$ and $d$ of one elementary extension, the value $D(\tp(c),\tps(d))$ need not equal $\varphi(c,d)$.
For instance, in the first-order fragment, let $M$ carry an equivalence relation $E$, two-valued, with infinitely many infinite classes, let $\varphi=E$, and let $c$ and $d$ be elements of one new class of an elementary extension.
Then $\varphi(c,d)=1$, while $\tp(c)$ and $\tps(d)$ take only the value $-1$, and therefore $D(\tp(c),\tps(d))=-1$.
As with the definitions of types in first-order logic, the value $D$ may be read heuristically as the value of $\varphi$ for an element realizing $\tp(c)$ placed generically with respect to $d$.

\section{Expressive power demands definitions compatible with limits}\label{sec:examples}

Theorem~\ref{thm:A} asks more of a definition than agreement with the type on the model: continuity on the realized types, and compatibility with limits.
The examples of this section show that neither requirement can be omitted, even when the fragment is first-order, and that the passage to realized limits can render stable a formula that first-order logic declares unstable.

\begin{example}[The double limit condition fails for an unstable formula]\label{ex:Q}
Let the vocabulary consist of one binary predicate symbol $\Slt$ with a priori bound $1$, let $\frag$ be the set of first-order formulas, let $M$ be the ordered set $\QQ$, in which $a\Slt b$ has the value $1$ if $a<b$ and $-1$ otherwise, and let $\varphi(x,y)$ be the formula $x\Slt y$.
For every first-order formula $\theta$ there are a finite set $V_\theta$ of real numbers, depending only on $\theta$, and, for each $v\in V_\theta$, a formula $\theta_v$ of classical first-order logic in the symbol $\Slt$, such that in every structure in which $\Slt$ takes only the values $1$ and $-1$, the formula $\theta$ takes values in $V_\theta$ and takes the value $v$ exactly where $\theta_v$ holds.
The claim is proved by induction on $\theta$.
For a supremum over a variable $u$, the value $w$ is taken exactly where $\exists u\,\theta_w\wedge\bigwedge_{v\in V_\theta,\,v>w}\neg\exists u\,\theta_v$ holds.
The ordered set $\RR$, with the same convention, is an elementary extension of $\QQ$ in classical first-order logic, since the theory of dense linear orders without endpoints is model complete, and therefore $\QQ\eleq\RR$.
Let $(a_m)_{m<\omega}$ and $(b_n)_{n<\omega}$ be increasing sequences of rational numbers with limit $\sqrt2$, and let $c=d=\sqrt2$ in $\RR$.
For a rational number $b$, the value $\varphi(a_m,b)$ converges to $\varphi(\sqrt2,b)$, and for a rational number $a$, the value $\varphi(a,b_n)$ converges to $\varphi(a,\sqrt2)$.
Hence the element $\sqrt2$ realizes the limits of the types of both sequences along all nonprincipal ultrafilters $\mathcal U$ and $\mathcal V$.
Nevertheless $\varphi(a_m,\sqrt2)=1$ for every $m$ and $\varphi(\sqrt2,b_n)=-1$ for every $n$, so the generic double limit condition fails.
The type of the cut at $\sqrt2$ is still defined on $\QQ$ by the formula $\join_{a\in\QQ,\,a>\sqrt2}(a\Slt y)$ of $\LR$, whose terms have the common a priori bound $1$: at a rational number $b$, the formula has the value $1$ exactly when some rational number $a>\sqrt2$ satisfies $a<b$, that is, exactly when $\sqrt2<b$.
\end{example}

\begin{example}[The generic condition holds where the double limit condition fails]\label{ex:N}
Let the vocabulary be as in \cref{ex:Q}, let $M$ be the ordered set $\NN$ with the same convention, and let $\varphi(x,y)$ be the formula $x\Slt y$.
The sequences $a_m=m$ and $b_n=n$ give $\lim_m\lim_n\varphi(a_m,b_n)=1$ and $\lim_n\lim_m\varphi(a_m,b_n)=-1$, so Grothendieck's double limit condition fails in $M$.

Let $\pi_0=\unity$, and, for a positive integer $n$, let
\[
 \pi_n(x)=\sup_{x_1}\cdots\sup_{x_n}\bigl((x_1\Slt x_2)\wedge\cdots\wedge(x_{n-1}\Slt x_n)\wedge(x_n\Slt x)\bigr).
\]
In $M$ the value $\pi_n^M(m)$ is $1$ if $m\geq n$ and $-1$ otherwise.
Let
\[
 \sigma=\inf_x\join_{n<\omega}\bigl(-\pi_{n+1}(x)\bigr),
 \qquad
 \tau=\inf_u\inf_v\bigl((u\Slt v)\vee-(u\Slt v)\bigr),
\]
where the join is permitted because all of the terms have a priori bound $1$.
For natural numbers $n$ and $b$, let $\epsilon$ be $1$ if $n<b$ and $-1$ otherwise, let $\epsilon^*$ be $1$ if $b<n$ and $-1$ otherwise, and let
\[
 \zeta_{n,b}(y)=\inf_x\bigl(-\pi_n(x)\vee\pi_{n+1}(x)\vee\epsilon\,(x\Slt y)\bigr),
 \qquad
 \zeta^*_{n,b}(y)=\inf_x\bigl(-\pi_n(x)\vee\pi_{n+1}(x)\vee\epsilon^*\,(y\Slt x)\bigr).
\]
Let $\frag$ be the smallest countable fragment that contains $\sigma$, $\tau$, and the formulas $\zeta_{n,b}$ and $\zeta^*_{n,b}$ for all natural numbers $n$ and $b$.
In $M$ the sentences $\sigma$ and $\tau$ have the value $1$, and so do the formulas $\zeta_{n,b}$ and $\zeta^*_{n,b}$ at the element $b$: at an element $x\ne n$ either $\pi_n(x)=-1$ or $\pi_{n+1}(x)=1$, and at $x=n$ the last term has the value $1$ by the choice of $\epsilon$ and of $\epsilon^*$.

Let $e$ be an element of an elementary extension $N$ of $M$ for $\frag$.
Since $\tau^N=1$, the predicate $\Slt$ takes only the values $1$ and $-1$ in $N$, and so do the formulas $\pi_n$.
Since $\sigma^N=1$, some formula $\pi_{n+1}$ has the value $-1$ at $e$.
Let $n$ be the least such number; then $\pi_n^N(e)=1$.
Since $\zeta_{n,b}^N(b)=1$, the value of the last term at $x=e$ is $1$, that is, $(e\Slt b)^N=\epsilon=(n\Slt b)^M$, and likewise $(b\Slt e)^N=(b\Slt n)^M$.
Hence every realized $\varphi$-type and every realized $\varphi^*$-type over $M$ is the type of an element of $M$.

The generic double limit condition holds.
Let sequences and ultrafilters be given as in \cref{def:exchange}, with limits in $\Rx$ and $\Ry$ realized by elements $c$ and $d$, and let $m_0$ and $n_0$ be natural numbers with $\tp(c)=\tp(m_0)$ and $\tps(d)=\tps(n_0)$.
Along $\mathcal U$ the values $\varphi(a_m,m_0)$ converge to $\varphi(m_0,m_0)=-1$, and the values $\varphi(a_m,m_0+1)$ converge to $\varphi(m_0,m_0+1)=1$.
These values lie in $\{-1,1\}$, so $m_0\leq a_m<m_0+1$, that is, $a_m=m_0$, for $\mathcal U$-almost all $m$, and likewise $b_n=n_0$ for $\mathcal V$-almost all $n$.
Both limits of \cref{def:exchange} are therefore equal to the value of $m_0\Slt n_0$.
On the other hand, the sequences $a_m=m$ and $b_n=n$ show, by \cref{thm:extension} with $P=X$ and $Q=Y$, that $\varphi$ has no extension to $X\times Y$ that is continuous in each variable.
\end{example}

\begin{example}[The half graph in first-order logic]\label{ex:Nfo}
This example realizes \cref{ex:halfgraph} in first-order logic.
Let the vocabulary, the structure $M=\NN$ and the formula $\varphi(x,y)=x\Slt y$ be as in \cref{ex:N}, and let $\frag$ be the set of first-order formulas.
The sentence $\tau$ and the formulas $\pi_n$ and $\zeta_{n,b}$, $\zeta^*_{n,b}$ of \cref{ex:N} are first-order.
Let $e$ be an element of an elementary extension $N$ of $M$ for $\frag$.
The predicate $\Slt$ is two-valued in $N$ because $\tau^N=1$.
If $\pi_{n+1}^N(e)=-1$ for some $n$, then, for the least such $n$, the argument of \cref{ex:N} gives $\tp(e)=\tp(n)$ and $\tps(e)=\tps(n)$.
Otherwise $\pi_{b+1}^N(e)=1$ for every $b\in\NN$, and the first-order formulas $\inf_x(-\pi_{b+1}(x)\vee(y\Slt x))$ and $\inf_x(-\pi_{b+1}(x)\vee-(x\Slt y))$, which have the value $1$ at $y=b$ in $M$, give $(b\Slt e)^N=1$ and $(e\Slt b)^N=-1$.
Such elements exist, for instance in an ultrapower of $M$ by a nonprincipal ultrafilter, which is an elementary extension by \L o\'s's theorem~\cite{Keisler}.
Hence $\Rx$ consists of the types $\tp(m)$ and the constant function $p_\infty=-1$, and $\Ry$ consists of the types $\tps(n)$ and the constant function $q_\infty=1$.
The types $\tp(m)$ converge to $p_\infty$ and the types $\tps(n)$ converge to $q_\infty$.
Every realized $\varphi$-type has a continuous definition: a formula in the instances that agrees with the type on $M_y$ and induces a continuous function on $\Ry$, with no requirement of compatibility with limits.
For $\tp(m)$ such a definition is the instance $\varphi(m,y)$, whose value at $q_\infty$ is $1$, and for $p_\infty$ it is the formula $-\unity$.
Symmetrically, every realized $\varphi^*$-type has a continuous definition on $\Rx$: the instance $\varphi(x,n)$ for $\tps(n)$, with value $-1$ at $p_\infty$, and the formula $\unity$ for $q_\infty$.
The generic double limit condition nevertheless fails: for nonstandard elements $c$ and $d$ and the sequences $a_m=m$ and $b_n=n$, the limit of $\varphi(a_m,d)$ is $1$ and the limit of $\varphi(c,b_n)$ is $-1$.
The type $p_\infty$ is not generically definable: a definition $\theta$ of $p_\infty$ would satisfy $\tilde\theta(\tps(n))=p_\infty(n)=-1$, hence $\tilde\theta(q_\infty)=-1$ by continuity, while compatibility with the limits of the instances $\varphi(m,y)$ at $q_\infty$ forces $\tilde\theta(q_\infty)=1$.
Continuity cannot be dropped from the definition of generic definability either.
The formula $\meet_{a\in\NN}\varphi(a,y)$, whose terms have the common a priori bound $1$, takes the value $-1$ at every $\tps(n)$ and the value $1$ at $q_\infty$, and it is compatible with the limits for $p_\infty$, as the instances $\varphi(m,y)$ are for the types $\tp(m)$.
The function that the formula induces on $\Ry$ is, however, discontinuous at $q_\infty$.
\end{example}

\section{Finite definitions and the counting of types rest on compactness}\label{sec:finite}

In first-order logic, every type of a stable formula over a countable model is definable by uniform limits of finite combinations of instances, and the space of types is separable for the uniform metric.
In $\LR$ the first becomes a property of individual types, and the second gives way to a dichotomy.
In this section we determine exactly when a realized type has such finite definitions, show by an example that a formula satisfying the generic double limit condition may have continuum many realized types at mutual distance $2$, and, for relational vocabularies, put in place of separability a dichotomy from descriptive set theory, together with consequences of Baire category for the Henkin types.
We close with the predicates that formulas define on the realized types when these are few.

A \emph{finite combination of instances} is a function on $Y$ of the form $q\mapsto g(q(a_1),\dots,q(a_k))$, where $a_1,\dots,a_k\in A$ and $g$ is built from the coordinates and the constant $1$ by rational scalar multiplication, addition, maximum and minimum.
Each coordinate function $q\mapsto q(a)$ extends the row $\rw_a$ from the columns to $Y$.
Such finite combinations are continuous on $Y$.

\begin{proposition}\label{prop:finite}
Let $p\in X$ be given.
The following conditions are equivalent:
\begin{enumerate}[label=\textup{(\arabic*)}]
\item there is a continuous function $G$ on $Y$ with $G(\cm_b)=p(b)$ for every $b\in B$;
\item for every real number $\epsilon>0$ there is a finite combination of instances $h$ with $|h(\cm_b)-p(b)|\leq\epsilon$ for every $b\in B$.
\end{enumerate}
\end{proposition}

\begin{proof}
Suppose~(1).
The finite combinations of instances form a set of continuous functions on the compact space $Y$ that contains the rational constants and is closed under rational scalar multiplication, addition, maxima and minima.
For points $q\ne q'$ of $Y$, real numbers $\alpha$ and $\beta$, and $\epsilon>0$, choose $a\in A$ with $q(a)\ne q'(a)$ and rational numbers $s$ and $u$ with $|sq(a)+u-\alpha|<\epsilon$ and $|sq'(a)+u-\beta|<\epsilon$.
The finite combination $q\mapsto sq(a)+u$ takes values within $\epsilon$ of $\alpha$ and $\beta$ at $q$ and $q'$.
The proof of the lattice form of the Stone--Weierstrass theorem~\cite{Stone1948} then applies with approximate interpolation.
For $q,q'\in Y$ choose $h_{q,q'}$ with $|h_{q,q'}-G|<\epsilon$ at $q$ and at $q'$, a rational constant if $q=q'$.
For fixed $q$, compactness gives finitely many $q'$ such that $h_q=\min_{q'}h_{q,q'}$ satisfies $h_q<G+\epsilon$ on $Y$ and $h_q>G-\epsilon$ at $q$, and compactness again gives finitely many $q$ such that $\max_qh_q$ is within $\epsilon$ of $G$ on $Y$.
This function is a finite combination of instances, which gives~(2).

Suppose~(2), and choose finite combinations of instances $h_k$ with $|h_k(\cm_b)-p(b)|\leq1/k$ for every $b\in B$.
The continuous functions $h_k$ satisfy $|h_k-h_l|\leq1/k+1/l$ on the dense set of columns, hence on $Y$, so they converge uniformly to a continuous function $G$ on $Y$ with $G(\cm_b)=p(b)$.
\end{proof}

\begin{corollary}\label{cor:classical}
Let sets $P$ and $Q$ of admissible limits be given, with $Q=Y$.
If the exchange condition for $(P,Q)$ holds, then every $p\in P$ satisfies the equivalent conditions of \cref{prop:finite}.
\end{corollary}

\begin{proof}
By \cref{thm:extension}, the function $D(p,\cdot)$ is continuous on $Q=Y$, and $D(p,\cm_b)=p(b)$ by \cref{thm:limit}.
\end{proof}

For $P=X$ and $Q=Y$, \cref{cor:classical} is the countable form of Grothendieck's criterion, with the conclusion of the Stone--Weierstrass theorem.

When $\frag$ consists of first-order formulas, every point $q$ of $Y$ is realized.
Let $\cm_{b_n}\to q$, and let $\mathcal V$ be a nonprincipal ultrafilter on $\omega$.
By \L o\'s's theorem for first-order real-valued logic~\cite{Keisler}, the ultrapower of $M$ by $\mathcal V$ is an elementary extension of $M$ through the diagonal embedding, and the class $d$ of the sequence $(b_n)_{n<\omega}$ satisfies $\varphi(a,d)=\lim_{n\to\mathcal V}\varphi(a,b_n)=q(a)$.
Then $\Ry=Y$ and, symmetrically, $\Rx=X$, and \cref{cor:classical} recovers the passage from the double limit condition to definability by finite combinations of instances, for countable models.

A set $S\subseteq X$ is \emph{few} if $S$ is separable for the uniform metric $\delta_X$.
For a function $\varphi$ with values in $\{-1,1\}$, distinct points of $X$ are at $\delta_X$-distance $2$, and the few sets are then exactly the countable ones.

\begin{proposition}\label{prop:few}
If every point of a set $S\subseteq X$ satisfies the equivalent conditions of \cref{prop:finite}, then $S$ is few.
\end{proposition}

\begin{proof}
For $p\in S$, the continuous function $\hat p$ on $Y$ of condition~(1) is unique, since the columns are dense in $Y$, and the supremum of $|\hat p-\hat p'|$ over $Y$ equals the supremum over the columns, which is $\delta_X(p,p')$.
The map $p\mapsto\hat p$ is therefore an isometric embedding of $(S,\delta_X)$ into the space of continuous functions on the compact metrizable space $Y$ with the supremum norm.
This space is separable, and every subset of a separable metric space is separable.
\end{proof}

The exchange condition alone does not make the admissible limits few.

\begin{example}[Continuum many admissible limits]\label{ex:many}
Let $B=\NN$, let $A$ be the countable set of functions $a\colon\NN\to\{-1,1\}$ that take the value $1$ at only finitely many points, and let $\varphi(a,n)=a(n)$.
The rows are the elements of $A$, and $X$ is the set of all functions $\NN\to\{-1,1\}$.
The columns $\cm_n$, given by $\cm_n(a)=a(n)$, are pairwise distinct, and $Y$ consists of the columns and the constant function $-1$, their only cluster point.
For every $n_0$, let $s_{n_0}\in A$ take the value $1$ exactly at $n_0$.
Let $P=X$, and let $Q$ be the set of columns.
The exchange condition holds: if $\cm_{b_n}\to\cm_{n_0}$ along $\mathcal V$, then $s_{n_0}(b_n)\to1$, so $b_n=n_0$ for $\mathcal V$-almost all $n$, and both limits of \cref{def:exchange} equal $p(n_0)$.
The set $P$ consists of continuum many points at mutual $\delta_X$-distance $2$; thus $P$ is not few, and, by \cref{prop:few}, some point of $P$ does not satisfy the conditions of \cref{prop:finite}.
Since the columns are isolated in $Y$ and converge to the constant function $-1$, the points of $P$ that satisfy them are exactly the eventually constant ones.
\end{example}

\begin{example}[Continuum many realized types]\label{ex:manylogic}
This example realizes the phenomenon of \cref{ex:many}, continuum many admissible limits under the exchange condition, with realized types.
The space $Y$ may have more cluster points than in \cref{ex:many}.
Let the vocabulary have two sorts, \emph{points} and \emph{indices}, together with a binary predicate symbol $\Slt$ on indices and a predicate symbol $\symb{P}$ on pairs of a point and an index, both with a priori bound $1$.
Let $N_0$ be the structure whose indices are the natural numbers, with $\Slt$ as in \cref{ex:N}, and whose points are all functions $f\colon\NN\to\{-1,1\}$, with $\symb{P}(f,i)=f(i)$.
Let $\varphi(x,y)$ be the formula $\symb{P}(x,y)$, with $x$ a point variable and $y$ an index variable.
Let $\pi_n$ and $\sigma$ be the formulas of \cref{ex:N}, on the sort of indices, let $\tau$ be the sentence $\inf_u\inf_v|u\Slt v|\wedge\inf_x\inf_v|\symb{P}(x,v)|$, and, for every natural number $n$, let
\[
 \chi_n(x)=\inf_u\inf_v\bigl(-\pi_n(u)\vee\pi_{n+1}(u)\vee-\pi_n(v)\vee\pi_{n+1}(v)\vee\epsilon(x,u,v)\bigr),
\]
where $\epsilon(x,u,v)=(\symb{P}(x,u)\wedge\symb{P}(x,v))\vee(-\symb{P}(x,u)\wedge-\symb{P}(x,v))$ has the value $1$ exactly when $\symb{P}(x,u)=\symb{P}(x,v)$ in a structure in which $\symb{P}$ is two-valued.
Let $\frag$ be the smallest countable fragment that contains $\sigma$, $\tau$ and the formulas $\chi_n$.
These sentences and formulas have the value $1$ in $N_0$, at every point in the case of $\chi_n$, since exactly one index has exactly $n$ predecessors.
For every natural number $n$, let $s_n$ be the point with $s_n(n)=1$ and $s_n(i)=-1$ for $i\ne n$.
By \cref{lem:ls}, there is a countable structure $M\eleq N_0$ that contains all indices and all points $s_n$.

Every function $f\colon\NN\to\{-1,1\}$ is a point of $N_0$, and $\tp(f)(n)=f(n)$.
The realized $\varphi$-types over $M$ are therefore continuum many, at mutual distance $2$, and they are not few.

Let $e$ be an index of an elementary extension $N$ of $M$ for $\frag$.
As in \cref{ex:N}, the sentences $\sigma$ and $\tau$ give a natural number $n$ such that $e$ has exactly $n$ predecessors in the sense of the formulas $\pi_n$ and $\pi_{n+1}$.
For every point $a$ of $M$, the value $\chi_n^N(a)=1$, taken at $u=e$ and $v=n$, then gives $\symb{P}(a,e)=\symb{P}(a,n)$.
Hence every realized $\varphi^*$-type over $M$ is the type of an index of $M$.

The generic double limit condition holds.
Let sequences and ultrafilters be given as in \cref{def:exchange}, with limits in $\Rx$ and $\Ry$ realized by elements $c$ and $d$, and let $n_0$ be a natural number with $\tps(d)=\tps(n_0)$.
At the point $s_{n_0}$ of $M$, the values $\symb{P}(s_{n_0},b_n)$ converge along $\mathcal V$ to $\symb{P}(s_{n_0},n_0)=1$, so $b_n=n_0$ for $\mathcal V$-almost all $n$, and $\lim_{n\to\mathcal V}\varphi(c,b_n)=\varphi(c,n_0)$.
On the other side, $\lim_{m\to\mathcal U}\varphi(a_m,d)=\lim_{m\to\mathcal U}\varphi(a_m,n_0)=\varphi(c,n_0)$, since $c$ realizes the limit of the types $\tp(a_m)$ along $\mathcal U$ and $n_0$ is an index of $M$.
By \cref{prop:few}, some realized $\varphi$-type is not definable by finite combinations of instances.
The points of $Y$ outside $\Ry$ are the cluster points of the types $\tps(n)$.
None of these cluster points is realized: every realized $\varphi^*$-type is some $\tps(n_0)$, which takes the value $1$ at $s_{n_0}$, while $\tps(n)(s_{n_0})=-1$ for $n\ne n_0$.
\end{example}

For analytic sets of limits, descriptive set theory supplies a dichotomy in place of compactness, a metric form of the perfect set theorem for analytic sets, the tool with which Morley counted the countable models of a sentence of $\Loo$~\cite{Morley}.

\begin{proposition}[Few or a perfect set]\label{prop:dichotomy}
Let $S\subseteq X$ be a nonempty analytic set.
Then exactly one of the following holds:
\begin{enumerate}[label=\textup{(\arabic*)}]
\item the set $S$ is few;
\item there are a real number $\epsilon>0$ and a subset of $S$ homeomorphic, in the topology of $X$, to the Cantor space, any two distinct points of which are at $\delta_X$-distance greater than $\epsilon$.
\end{enumerate}
\end{proposition}

\begin{proof}
A set as in~(2) is uncountable and $\epsilon$-separated for $\delta_X$, so~(1) and~(2) exclude each other.
The metric $\delta_X$ is the supremum of the continuous functions $(p,p')\mapsto|p(b)-p'(b)|$ on $X\times X$, and is therefore lower semicontinuous: for every $\epsilon>0$, the set $\Gamma_\epsilon$ of pairs $(p,p')$ with $\delta_X(p,p')>\epsilon$ is open in $X\times X$.
There is a continuous map $f$ from the Baire space $\omega^\omega$ onto $S$~\cite[Section~14.A]{Kechris}, and the set $\Gamma'_\epsilon$ of pairs $(s,s')$ of $\omega^\omega\times\omega^\omega$ with $(f(s),f(s'))\in\Gamma_\epsilon$ is an open symmetric irreflexive relation on $\omega^\omega$.
By Feng's theorem~\cite[Theorem~1.1]{Feng}, either $\omega^\omega$ is the union of countably many sets $C_i$ none of which contains a pair of $\Gamma'_\epsilon$, or there is a nonempty perfect set $K'\subseteq\omega^\omega$ any two distinct points of which form a pair of $\Gamma'_\epsilon$.

In the second case, the map $f$ is injective on $K'$, since $\delta_X(f(s),f(s'))>\epsilon$ for distinct $s,s'\in K'$.
The set $K'$ is closed in $\omega^\omega$, hence a nonempty perfect Polish space, so $K'$ contains a compact subset $K$ homeomorphic to the Cantor space~\cite[Theorem~6.2]{Kechris}, and $f$ maps $K$ homeomorphically onto a subset of $S$ as in~(2).
If the second case fails for every $\epsilon=1/k$, then for every $k$ the sets $f(C_i)$ cover $S$, and any two points of one of them are at $\delta_X$-distance at most $1/k$.
Choosing one point in each nonempty set $f(C_i)$, for all $k$ and $i$, gives a countable subset of $S$ that is dense for $\delta_X$, which is~(1).
\end{proof}

For a function with values in $\{-1,1\}$, \cref{prop:dichotomy} reduces to the perfect set theorem for analytic sets, and in \cref{ex:many} the second case holds, together with the exchange condition.

Baire category gives joint continuity of the extension at many points when the admissible limits are parametrized by Polish spaces.

\begin{proposition}\label{prop:baire}
Let sets $P$ and $Q$ of admissible limits be given, and let $H$ and $H'$ be Polish spaces with continuous maps $\pi$ of $H$ onto $P$ and $\pi'$ of $H'$ onto $Q$.
If the exchange condition for $(P,Q)$ holds, then the function $(h,k)\mapsto D(\pi(h),\pi'(k))$ on $H\times H'$ is continuous in each variable, and is jointly continuous at every point of a comeager subset of $H\times H'$.
\end{proposition}

\begin{proof}
The function is continuous in each variable by \cref{thm:extension}, since $\pi$ and $\pi'$ are continuous.
A real-valued function on the product of two metrizable spaces that is continuous in each variable is a pointwise limit of continuous functions, by Lebesgue's theorem in the generality given by Rudin~\cite{Rudin}, and therefore of Baire class~$1$ on the metrizable space $H\times H'$.
The points of continuity of a function of Baire class~$1$ on a Polish space form a comeager set~\cite[Theorem~24.14]{Kechris}.
\end{proof}

The set of points of joint continuity is a $G_\delta$ set, so the Kuratowski--Ulam theorem~\cite[Theorem~8.41]{Kechris} applies: for comeager many $h\in H$, the function of \cref{prop:baire} is jointly continuous at the point $(h,k)$ for comeager many $k\in H'$.

The Henkin parametrization gives more: uniform approximation by rows yields joint continuity along a dense set of entire strips.
Here Baire genericity refers to category in the Polish space of Henkin types, while the generic double limit condition concerns limits realized in elementary extensions.

\begin{proposition}\label{prop:genericrows}
Suppose that the vocabulary is relational.
Then the set of Henkin types $h\in H$ such that $\pi_x(h)$ is a limit, for the uniform metric $\delta_X$, of a sequence of rows contains a dense $G_\delta$ subset of $H$, and is therefore comeager in $H$.
For every such $h$, the type $\pi_x(h)$ is definable by finite combinations of instances.
\end{proposition}

\begin{proof}
For $a\in M_x$ let $\lambda_a$ be the sentence $\sup_y|\varphi(e_x,y)-\varphi(a,y)|$ of $\frag_{M,C}$.
The supremum over the constants of the sort of $y$ ranges, among others, over the constants of the elements of $M$, so $\lambda_a^h\geq\delta_X(\pi_x(h),\rw_a)$ for every $h\in H$.
For $\epsilon>0$, the set $W_\epsilon$ of $h\in H$ with $\lambda_a^h<\epsilon$ for some $a\in M_x$ is open in $H$.
The set $W_\epsilon$ is dense.
Let a nonempty basic open subset of $H$ be given by finitely many conditions $\theta_i\in(\alpha_i,\beta_i)$ with rational endpoints $\alpha_i$ and $\beta_i$, for $i<k$, on sentences $\theta_i=\theta'_i(e_x,\bar w,\bar m)$ of $\frag_{M,C}$, where $\bar w$ lists the other constants of $C$ that occur and $\bar m$ the constants of elements of $M$, and let $h$ belong to the set.
Let $\Theta(x,\bar u,\bar m)=\bigwedge_{i<k}\bigl((\theta'_i-\alpha_i\unity)\wedge(\beta_i\unity-\theta'_i)\bigr)$, a formula of $\frag$ with parameters from $M$.
In the structure $N$ realizing $h$, which is an elementary extension of $M$ by \cref{thm:henkin}, the value of $\sup_x\sup_{\bar u}\Theta$ at $\bar m$ is positive, so the same holds in $M$, and there are $a\in M_x$ and a tuple $\bar a'$ of elements of $M$ with $\Theta^M(a,\bar a',\bar m)>0$.
Let $h'$ be the Henkin type obtained, as in the proof of \cref{thm:henkin}, from $M$ itself and an assignment of the constants of $C$ onto $M$ that sends $e_x$ to $a$ and $\bar w$ to $\bar a'$.
Then $h'\in H$, $h'$ satisfies the conditions $\theta_i\in(\alpha_i,\beta_i)$, and $\lambda_a^{h'}=0$, so $h'\in W_\epsilon$.
Hence $\bigcap_{k\geq1}W_{1/k}$ is a dense $G_\delta$ subset of $H$, contained in the set of the statement, since for $h$ in this set there are $a_k\in M_x$, for positive integers $k$, with $\delta_X(\pi_x(h),\rw_{a_k})<1/k$.
The coordinate functions $q\mapsto q(a_k)$ are finite combinations of instances that approximate $\pi_x(h)$ within $1/k$ on the columns, which gives condition~(2) of \cref{prop:finite}.
\end{proof}

Baire-generic Henkin types therefore give local types that are approximately realized in $M$, with or without the generic double limit condition.
More precisely, the set of $h\in H$ for which $\pi_x(h)$ cannot be approximated uniformly by rows is meager in $H$.

\begin{corollary}\label{cor:henkin}
Suppose that the vocabulary is relational, and let $H$ be the Polish space of Henkin types with coordinate maps $\pi_x$ and $\pi_y$ of \cref{thm:henkin}.
Then the dichotomy of \cref{prop:dichotomy} holds for the realized $\varphi$-types.
If $\varphi$ satisfies the generic double limit condition over $M$, then there are dense $G_\delta$ subsets $G_x$ and $G_y$ of $H$ such that the function
\[
 K(h,k)=D(\pi_x(h),\pi_y(k))
\]
on $H\times H$ is continuous in each variable and jointly continuous at every point of $(G_x\times H)\cup(H\times G_y)$.
\end{corollary}

\begin{proof}
The set $\Rx$ is nonempty and analytic by \cref{thm:henkin}, so \cref{prop:dichotomy} applies.
Separate continuity follows from \cref{thm:extension} and continuity of the coordinate maps.
For joint continuity, we use the uniform approximation established in \cref{prop:genericrows}.
Let $\lambda_a$ and $W_\epsilon$ be as in its proof, and let $G_x=\bigcap_{n\geq1}W_{1/n}$, a dense $G_\delta$ subset of $H$.
For $h\in G_x$, $k\in H$ and a real number $\eta>0$, choose $a\in M_x$ with $\lambda_a^h<\eta/4$.
The function $h'\mapsto\lambda_a^{h'}$ is continuous on $H$, as is $k'\mapsto\pi_y(k')(a)$, so there are neighborhoods $U$ of $h$ and $V$ of $k$ such that
\[
 \lambda_a^{h'}<\eta/3,\qquad
 |\pi_y(k')(a)-\pi_y(k)(a)|<\eta/3
 \quad(h'\in U,\ k'\in V).
\]
By \cref{thm:limit}, the function $D$ is $1$-Lipschitz in its first variable for $\delta_X$ and satisfies $D(\rw_a,q)=q(a)$.
The bound $\delta_X(\pi_x(h'),\rw_a)\leq\lambda_a^{h'}$ from the proof of \cref{prop:genericrows} therefore gives
\[
 \begin{split}
 |K(h',k')-K(h,k)|
 &\leq\lambda_a^{h'}+|\pi_y(k')(a)-\pi_y(k)(a)|+\lambda_a^h\\
 &<\eta/3+\eta/3+\eta/4<\eta
 \end{split}
\]
for $h'\in U$ and $k'\in V$.
Thus $K$ is jointly continuous at every point of $G_x\times H$.
The symmetric argument gives a dense $G_\delta$ subset $G_y$ of $H$ with joint continuity at every point of $H\times G_y$.
\end{proof}

The analytic description of realized types is exact even under stability.
We now realize every analytic set of binary patterns containing all patterns that take the value $1$ at only finitely many coordinates as a space of realized local types.
Let $C=\{-1,1\}^{\NN}$ with the product topology, and let $\mathrm{Fin}$ consist of the patterns that take the value $1$ at only finitely many coordinates.

\begin{keytheorem}[Analytic sets as spaces of realized types]\label{prop:analytic}
For every analytic set $A\subseteq C$ containing $\mathrm{Fin}$, there are a countable relational vocabulary, a countable fragment $\frag$, a countable structure $M$ with index sort $M_y=\NN$, and a two-valued formula $\varphi(x,y)$ satisfying the generic double limit condition over $M$, such that $X=C$, $\Rx=A$ under the coordinate identification, and every realized $\varphi^*$-type over $M$ is a column.
\end{keytheorem}

\begin{proof}
There is a tree $T$ of pairs $(s,t)$ of finite sequences of the same length, with values in $\{-1,1\}$ and in $\NN$, such that $A$ is the projection of the set $[T]$ of infinite branches $(u,v)$ of $T$~\cite[Section~14.A]{Kechris}.

Let the vocabulary have two sorts, \emph{points} and \emph{indices}, a predicate symbol $\symb{P}$ on pairs of a point and an index, predicate symbols $B_n$ and $W_{n,k}$ on points and $I_n$ on indices, for natural numbers $n$ and $k$, all with a priori bound $1$.
Let $N_0$ be the structure whose indices are the natural numbers and whose points are the branches $(u,v)\in[T]$, with $\symb{P}((u,v),j)=u(j)$, $B_n((u,v))=u(n)$, $W_{n,k}((u,v))=1$ if $v(n)=k$ and $-1$ otherwise, and $I_n(j)=1$ if $j=n$ and $-1$ otherwise.
Let $\varphi(x,y)$ be the formula $\symb{P}(x,y)$, with $x$ a point variable and $y$ an index variable.
Let $\frag$ be the smallest countable fragment that contains the following sentences, all of which have the value $1$ in $N_0$:
the sentences $\inf_x\inf_u|\symb{P}(x,u)|$, $\inf_x|B_n(x)|$, $\inf_x|W_{n,k}(x)|$ and $\inf_u|I_n(u)|$, which make the symbols two-valued;
the sentences $\inf_u(-I_m(u)\vee-I_n(u))$ and $\inf_x(-W_{n,k}(x)\vee-W_{n,l}(x))$, for $m\ne n$ and $k\ne l$;
the sentences $\inf_u\join_nI_n(u)$ and $\inf_x\join_kW_{n,k}(x)$, for every $n$;
the sentences $\inf_x\inf_u\bigl(-I_n(u)\vee(\symb{P}(x,u)\wedge B_n(x))\vee(-\symb{P}(x,u)\wedge-B_n(x))\bigr)$, which say that $\symb{P}(x,n)=B_n(x)$;
and the sentence
\[
 \inf_x\meet_{(s,t)\notin T}\ \bigvee_{i<|s|}\bigl(-s(i)B_i(x)\vee-W_{i,t(i)}(x)\bigr),
\]
which says that every initial segment of the pair coded by $x$ belongs to $T$; if every pair belongs to $T$, this sentence is omitted.
For every natural number $n$, let $s_n$ be the point of $C$ with $s_n(n)=1$ and $s_n(i)=-1$ for $i\ne n$, and choose $z_n\in[T]$ with first coordinate $s_n$, which exists since $s_n\in\mathrm{Fin}\subseteq A$.
By \cref{lem:ls}, there is a countable structure $M\eleq N_0$ that contains all indices and all points $z_n$.

For $u\in A$ and $(u,v)\in[T]$, the point $(u,v)$ of $N_0$ has $\tp((u,v))=u$.
Conversely, let $c$ be a point of an elementary extension $N$ of $M$ for $\frag$.
The sentences above have the value $1$ in $N$, so for every $n$ there is exactly one $k=v(n)$ with $W_{n,k}^N(c)=1$; with $u(n)=B_n^N(c)$, the last sentence gives $(u,v)\in[T]$, and the sentences on $I_n$ give $\varphi(c,n)=u(n)$.
Hence $\Rx=A$.
The space $X$ is all of $C$, since $\Rx\subseteq X$ by \cref{lem:approx} and $A$ contains the dense set $\mathrm{Fin}$.

On the other side, every index $e$ of $N$ satisfies $I_n^N(e)=1$ for some $n$, and then $\varphi(a,e)=B_n(a)=\varphi(a,n)$ for every point $a$ of $M$; every realized $\varphi^*$-type is a column $\cm_n$.
The argument of \cref{ex:manylogic}, with $z_{n_0}$ in place of $s_{n_0}$, shows that $\varphi$ satisfies the generic double limit condition over $M$.
\end{proof}

In particular, choose a non-Borel analytic set $A_0\subseteq C$ and apply the theorem to $A=A_0\cup\mathrm{Fin}$.
The set $A$ is analytic and non-Borel, since $A_0$ differs from $A$ by a subset of the countable set $\mathrm{Fin}$.
Thus stability accommodates non-Borel spaces of realized types, and the analytic conclusion of \cref{thm:henkin} is sharp.

In first-order logic the definable predicates on a space of types are the continuous functions on that space.
When the realized types are few, the Stone--Weierstrass theorem for separable metric spaces of the companion paper~\cite{SWPolish} gives the infinitary form of this fact, describing every function on the realized $\varphi^*$-types that a formula in the instances defines, and not only the definitions of types.

\begin{proposition}[Definable predicates on few realized types]\label{prop:fewpredicates}
If $r>0$ and the metric space $(\Ry,\delta_Y)$ is separable, then the functions $\tilde\theta$ induced by the formulas $\theta$ in the instances are exactly the bounded Lipschitz functions on $(\Ry,\delta_Y)$, and the uniform closure of the set of these functions is the space of bounded uniformly continuous functions on $(\Ry,\delta_Y)$.
If, moreover, $\varphi$ satisfies the generic double limit condition over $M$, then, for every realized $\varphi$-type $p$, the function $q\mapsto D(p,q)$ on $\Ry$ is $\tilde\theta$ for such a formula $\theta$.
\end{proposition}

\begin{proof}
Let $(a_i)_{i<\omega}$ enumerate $M_x$.
The coordinate functions $q\mapsto q(a_i)$ take values in $[-r,r]$, separate the points of $\Ry$, and have coordinate metric $\sup_i|q(a_i)-q'(a_i)|=\delta_Y(q,q')$.
Reading the instance $\varphi(a_i,y)$ as the $i$th nullary predicate symbol of the coordinate vocabulary of the companion paper~\cite{SWPolish} turns the formulas in the instances into the sentences for that vocabulary, and $\tilde\theta$ into the function that the sentence $\theta$ defines.
The first assertion then follows from Theorems~2.4 and~4.1 of the companion paper~\cite{SWPolish}.
The second follows from the first, since $q\mapsto D(p,q)$ is bounded by $r$ and $1$-Lipschitz for $\delta_Y$, by \cref{thm:limit}.
\end{proof}

The Lipschitz property in \cref{prop:fewpredicates} refers to the uniform metric $\delta_Y$, whose topology on $\Ry$ is in general finer than the topology of $\Ry$ as a subspace of $Y$.
A function induced by a formula in the instances need not be continuous for the second topology, as the formula $\meet_{a\in\NN}\varphi(a,y)$ of \cref{ex:Nfo} shows.
Continuity for the second topology, together with compatibility with limits, is what generic definability adds.

\begin{remark}[The role of Beth's theorem]\label{rem:beth}
The generic double limit condition determines the function $q\mapsto D(\tp(c),q)$ on $\Ry$ implicitly, and the function is $1$-Lipschitz for the uniform metric $\delta_Y$, by \cref{thm:limit}.
When $(\Ry,\delta_Y)$ is separable, \cref{prop:fewpredicates} turns the implicit definition into an explicit one, by a formula of $\LR$ in the instances.
This passage is the Lipschitz form of the approximate Beth property of the companion paper~\cite[Corollary~4.8]{SWPolish}, and the proof there writes the formula as the Lipschitz envelope of McShane, an infimum of cones over a dense sequence of realized types.
The formula $\psi_c$ is an explicit definition obtained without the hypothesis of separability.
For a relational vocabulary, separability cannot be omitted from the description of all definable predicates in \cref{prop:fewpredicates}.
If $(\Ry,\delta_Y)$ is not separable, the dichotomy of \cref{prop:dichotomy}, with the roles of rows and columns exchanged and applied to the analytic set $\Ry$ of \cref{thm:henkin}, gives $\epsilon>0$ and a set $K\subseteq\Ry$ homeomorphic to the Cantor space whose points are at mutual $\delta_Y$-distance greater than $\epsilon$.
Each of the $2^{\mathfrak c}$ functions from $K$ to $\{0,\epsilon\}$ is $1$-Lipschitz for $\delta_Y$ and extends, by McShane's formula truncated at $0$ and $\epsilon$, to a bounded $1$-Lipschitz function on $\Ry$, and distinct functions have distinct extensions.
There are only $\mathfrak c$ formulas in the instances, so some of these extensions are not induced by any formula.
\end{remark}

\section{Free approximations characterize stability}\label{sec:independence}

In the Harnik--Harrington theorem, an abstract independence relation, written with Makkai's symbol $\ind$, characterizes stability, and the axioms recalled in the Introduction determine the relation as nonforking~\cite{HH84}.
In the first-order case the ultrapower construction gives a joint realization at the generic value (\cref{prop:freepairs}); in $\LR$ no joint realization need give that value, but finite approximations by elements of $M$ still exist (\cref{lem:approx}).
We therefore place the relation on these approximations and characterize local stability by stationary ones.
The contexts specify the finitely many instances at which approximating elements are tested against the two local types, and stationarity makes the values of the approximations converge; the base and finite-character properties then identify their common limit with the canonical generic value.
These values exist even where joint realizations do not give them: the examples at the end of the section satisfy the double limit condition on all local limits, and in the first of them the two types have no joint realization in any elementary extension, whereas in the second every joint realization gives a value different from the generic one.

A \emph{context} is a triple $\gamma=(\epsilon,B,A)$, where $\epsilon>0$ and $B\subseteq M_y$ and $A\subseteq M_x$ are finite; a context is \emph{finer} than another if it has a smaller $\epsilon$ and larger sets.
For $p\in\Rx$ and $q\in\Ry$, a pair $(a,b)\in M_x\times M_y$ \emph{approximates $(p,q)$ in $\gamma$} if $|\varphi(a,b')-p(b')|<\epsilon$ for $b'\in B$ and $|\varphi(a',b)-q(a')|<\epsilon$ for $a'\in A$.
The set $B$ thus carries the instances at which $p$ is tested, and $A$ those at which $q$ is tested.

Consider a relation $a\anc{p}{q}{\gamma}b$, read ``$(a,b)$ is a free approximation of $(p,q)$ in $\gamma$'', that holds only of pairs $(a,b)$ that approximate $(p,q)$ in $\gamma$, and the following properties of such a relation:
\begin{enumerate}[label=\textup{(\arabic*)}]
\item \emph{monotonicity}: a free approximation of $(p,q)$ in a context is free in every coarser context;
\item \emph{existence}: every $(p,q)\in\Rx\times\Ry$ has a free approximation in every context;
\item \emph{stationarity}: for every $(p,q)$ and every $\eta>0$ there is a context in which any two free approximations $(a,b)$ and $(a',b')$ of $(p,q)$ satisfy $|\varphi(a,b)-\varphi(a',b')|<\eta$.
\end{enumerate}
When~(1)--(3) hold, the values of $\varphi$ at free approximations of $(p,q)$ converge along finer contexts, and their limit $F(p,q)$ is the \emph{free value} of $(p,q)$.
Two further properties concern the free value:
\begin{enumerate}[label=\textup{(\arabic*)},resume]
\item \emph{base}: $F(\rw_a,q)=q(a)$ and $F(p,\cm_b)=p(b)$ for $a\in M_x$ and $b\in M_y$;
\item \emph{finite character}: for every $(p,q)$ and every $\eta>0$ there are a finite $B_0\subseteq M_y$ and $\delta>0$ such that $|F(p',q)-F(p,q)|<\eta$ whenever $|p'(b)-p(b)|<\delta$ for $b\in B_0$, and symmetrically in $q$.
\end{enumerate}

\begin{keytheorem}[Stability and independence]\label{thm:independence}
The formula $\varphi$ satisfies the generic double limit condition over $M$ if and only if there is a relation of free approximation with properties~(1)--(5).
Every such relation has free value $F=D$, the generic value of \cref{sec:logic}.
\end{keytheorem}

\begin{proof}
If such a relation exists, then $F$ is defined on $\Rx\times\Ry$, extends $\varphi$ by~(4), and is continuous in each variable by~(5); \cref{thm:extension} gives the generic double limit condition and $F=D$.

Conversely, suppose that $\varphi$ satisfies the generic double limit condition, and declare $a\anc{p}{q}{\gamma}b$, for a context $\gamma=(\epsilon,B,A)$, when $(a,b)$ approximates $(p,q)$ in $\gamma$ and either $|\varphi(a,b)-q(a)|<\epsilon$ (a free approximation of the \emph{first kind}, in which $b$ is chosen after $a$) or $|\varphi(a,b)-p(b)|<\epsilon$ (one of the \emph{second kind}, in which $a$ is chosen after $b$).
Monotonicity is clear.
For existence, choose by \cref{lem:approx} an element $a$ whose row is within $\epsilon$ of $p$ on $B$, and then an element $b$ whose column is within $\epsilon$ of $q$ on $A\cup\{a\}$.
By \cref{thm:extension}, the function $D(\cdot,q)$ is continuous on $\Rx$, and $D(\rw_a,q)=q(a)$ by \cref{thm:limit}; hence in a fine enough context every free approximation of the first kind satisfies
\[
 |\varphi(a,b)-D(p,q)|\le|\varphi(a,b)-q(a)|+|q(a)-D(p,q)|<\eta/2,
\]
and symmetrically for the second kind.
Any two free approximations in this context therefore have values at distance less than $\eta$.
Stationarity follows, with $F=D$, and base and finite character then follow from \cref{thm:limit,thm:extension}.
The last assertion is the first part of the proof.
\end{proof}

The characterization places finite approximations in the role played by independent realizations in the first-order theory.
Base and finite character determine the free value, here through the uniqueness of separately continuous extensions (\cref{thm:extension}): the free value is the generic value $D$.
The relation itself need not be unique; the relation constructed in the proof is symmetric under the exchange of the two sides, since it admits approximations in both orders.

For relations over arbitrary base sets, symmetry follows from the other axioms once transitivity is stated on the left, by an argument of Kim in the form given by Adler~\cite{Adler}, which extracts indiscernible sequences in a saturated model.
The characterization of \cref{thm:independence} neither assumes nor yields the symmetry of the relation: under the generic double limit condition, the relation that admits only the approximations of the first kind, in which $b$ is chosen after $a$, has all five properties but need not be symmetric.
The continuity of the free value cannot be weakened to continuity in one variable.
In the half graph of \cref{ex:Nfo}, the same relation satisfies monotonicity, existence, stationarity, base and finite character in $p$, with free value $F(p,q)=\lim_kq(a_k)$ for rows $\rw_{a_k}$ converging to $p$, while the free value is discontinuous in $q$ at $(p_\infty,q_\infty)$ and the formula is unstable.

Finite character cannot be required jointly in the two variables, even in first-order logic.
Let $\varphi$ be a binary predicate symbol interpreted in a countably infinite structure $M$ as equality, with the value $1$ on the diagonal and $-1$ elsewhere, and let $\frag$ be first-order.
The limits of rows are the rows and the constant type $p_\infty=-1$, the limits of columns are the columns and $q_\infty=-1$, all of them are realized, and the exchange condition holds, with $D(p_\infty,q_\infty)=-1$ and $D(\rw_a,\cm_a)=\varphi(a,a)=1$.
For finite sets $A_0\subseteq M_x$ and $B_0\subseteq M_y$ and an element $a$ of $M$ outside both, the row $\rw_a$ agrees with $p_\infty$ on $B_0$ and the column $\cm_a$ agrees with $q_\infty$ on $A_0$, so $D$ is not jointly continuous at $(p_\infty,q_\infty)$.
The Henkin parametrization nevertheless gives joint continuity on the dense strips of \cref{cor:henkin}.

The generic value determines the free pairs of elements.
Suppose that $\varphi$ satisfies the generic double limit condition over $M$, and call a pair $(c,d)$ of elements of one elementary extension of $M$ \emph{free} if $\varphi(c,d)=D(\tp(c),\tps(d))$.

\begin{proposition}\label{prop:freepairs}
Let $c$ and $d$ be elements of an elementary extension $N$ of $M$, with $p=\tp(c)$ and $q=\tps(d)$.
If $\varphi$ satisfies the generic double limit condition over $M$, then the following hold:
\begin{enumerate}[label=\textup{(\arabic*)}]
\item The pair $(c,d)$ is free if and only if for every $\epsilon>0$ and every finite $B\subseteq M_y$ there is $a\in M_x$ with $|\varphi(a,b)-p(b)|<\epsilon$ for $b\in B$ and $|\varphi(a,d)-\varphi(c,d)|<\epsilon$, and if and only if the symmetric condition holds with an element of $M_y$.
\item If $c\in M_x$ or $d\in M_y$, then $(c,d)$ is free.
\item If $D$ is jointly continuous at $(p,q)$, then $(c,d)$ is free.
\item If $\frag$ consists of first-order formulas, then every $(p,q)\in\Rx\times\Ry$ is realized by a free pair, and $(c,d)$ is free exactly when $\varphi(c,d)$ is the value given at $d$ by the definition of $p$ over $M$.
\end{enumerate}
\end{proposition}

\begin{proof}
(1) Enumerate $M_y$ as $(e_i)_{i<\omega}$.
If the pair is free, \cref{lem:approx} gives elements $a_k$ whose rows converge to $p$, and $\varphi(a_k,d)=q(a_k)\to D(p,q)=\varphi(c,d)$ by \cref{thm:limit}.
Conversely, the condition with $\epsilon=1/k$ and $B=\{e_0,\dots,e_k\}$ gives elements $a_k$ whose rows converge to $p$ with $q(a_k)=\varphi(a_k,d)\to\varphi(c,d)$, while $q(a_k)\to D(p,q)$ by \cref{thm:limit}.
The other form is symmetric.

(2) is \cref{thm:limit}-(1).

(3) Enumerate $M_x$ as $(e'_i)_{i<\omega}$, and for $k\ge1$ choose rational numbers $t_i$, $s_i$ and $u$ within $1/(2k)$ of $\varphi(c,e_i)$, $\varphi(e'_i,d)$ and $\varphi(c,d)$, for $i<k$.
The formula
\[
 \sup_x\sup_y\Bigl(\bigwedge_{i<k}\bigl(\tfrac1k\unity-|\varphi(x,e_i)-t_i\unity|\bigr)\wedge\bigwedge_{i<k}\bigl(\tfrac1k\unity-|\varphi(e'_i,y)-s_i\unity|\bigr)\wedge\bigl(\tfrac1k\unity-|\varphi(x,y)-u\unity|\bigr)\Bigr)
\]
of $\frag$, with parameters in $M$, is positive in $N$, hence in $M$, which gives $a_k\in M_x$ and $b_k\in M_y$ with $\rw_{a_k}\to p$, $\cm_{b_k}\to q$ and $\varphi(a_k,b_k)\to\varphi(c,d)$.
Since $\varphi(a_k,b_k)=D(\rw_{a_k},\cm_{b_k})$, joint continuity gives $\varphi(c,d)=D(p,q)$.

(4) Let $d$ realize $q$ in $N$, let $\rw_{a_k}\to p$, and let $\mathcal U$ be a nonprincipal ultrafilter on $\omega$.
In the ultrapower $N^{\mathcal U}$, an elementary extension of $N$ by \L o\'s's theorem~\cite{Keisler}, the class $c'$ of $(a_k)_{k<\omega}$ realizes $p$ and satisfies $\varphi(c',d)=\lim_{\mathcal U}q(a_k)=D(p,q)$.
When $\frag$ is first-order, every point of $Y$ is realized (\cref{sec:finite}), and $D(p,\cdot)$ is therefore the continuous extension of $p$ to the compact space of all $\varphi^*$-types, that is, the definition of $p$ over $M$.
\end{proof}

In the first-order case, \cref{prop:freepairs}-(4) supplies a free joint realization of every pair of local types, with the value prescribed by the nonforking definition.
The following constructions separate this realization property from topological stability: both satisfy Grothendieck's double limit condition on all local limits.
In \cref{prop:nomeet}, the extension to the full compact spaces of local limits is jointly continuous, yet the designated types have no joint realization.
In \cref{prop:meet}, every local limit is realized and both local type spaces are compact, yet the designated types have no joint realization with the generic value.
By \cref{prop:freepairs}-(3), joint continuity makes any existing joint realization free; the first construction shows why existence remains a distinct requirement.
Both constructions use \emph{patterns} $\sigma$ in $C=\{-1,1\}^\omega$ with the product topology and two-valued unary predicate symbols $\symb P_n$, for $n<\omega$, interpreted by $\symb P_n(\sigma)=\sigma(n)$.

\begin{proposition}[Types that never meet]\label{prop:nomeet}
There are a countable relational vocabulary, a countable fragment $\frag$, a countable structure $M$ and a formula $\varphi$ that satisfies Grothendieck's double limit condition on all limits of types over $M$, together with $p\in\Rx$ and $q\in\Ry$ that are not realized by any pair of elements of one elementary extension of $M$.
\end{proposition}

\begin{proof}
Add two-valued binary predicate symbols $\symb G_n$, interpreted by $\symb G_n(\sigma,\tau)=1$ exactly when $\sigma(n)=\tau(n)$, and let
\[
 J(u,v)=\join_{n<\omega}\symb G_n(u,v),\qquad\varphi(u,v)=\join_{n<\omega}2^{-n}\symb G_n(u,v).
\]
On patterns, $J(\sigma,\tau)=1$ if $\sigma$ and $\tau$ agree somewhere and $-1$ otherwise, and $\varphi(\sigma,\tau)=2^{-m}$, where $m$ is the first place of agreement ($2^{-\infty}=0$).
The function $\varphi$ is continuous on $C\times C$.
Let $\Sigma$ consist of $\inf_u\inf_vJ(u,v)$ and of the sentences saying that the $\symb P_n$ and $\symb G_n$ are two-valued and that $\symb G_n(u,v)=1$ exactly when $\symb P_n(u)=\symb P_n(v)$, and let $\frag$ be the smallest fragment containing $\Sigma$ and $\varphi$.
Let $S$ be the countable set of patterns that take the value $1$ somewhere and $-1$ at all but finitely many places, and let $M$ be the structure on $S$.
The sets $S$, $S\cup\{\mathbf 1\}$ and $S\cup\{-\mathbf 1\}$, where $\mathbf 1$ and $-\mathbf 1$ are the constant patterns, are dense in $C$ and \emph{intersecting}: any two of their members agree somewhere.
The structures on them therefore satisfy $\Sigma$.

The only countable joins in $\frag$ are the substitution instances of $J$ and $\varphi$.
Interpret every formula of $\frag$ on $C$ by replacing $J$ with the constant $1$ and taking suprema over $C$; by induction on formulas, these functions are continuous, since a supremum over the compact space $C$ of a continuous function is continuous, and on an intersecting dense set they give the values in the corresponding structure, since the supremum over a dense set of a continuous function is the supremum over $C$.
Hence $M$ is an elementary substructure of each of the two structures on $S\cup\{\mathbf 1\}$ and $S\cup\{-\mathbf 1\}$.

Let $p$ be the $\varphi$-type of $\mathbf 1$ and $q$ the $\varphi^*$-type of $-\mathbf 1$.
For $k<\omega$, let $e_k\in S$ take the value $1$ only at $k$, and $f_k\in S$ the value $1$ exactly at $0,\dots,k$; then $p(e_k)=2^{-k}$ and $q(f_k)=2^{-(k+1)}$.
Suppose that $c$ and $d$ in an elementary extension $N$ of $M$ realize $p$ and $q$. The structure $N$ satisfies $\Sigma$; from $\varphi(c,e_k)=2^{-k}$ and two-valuedness, $\symb G_n(c,e_k)=-1$ for $n<k$, so $\symb P_n(c)=1$ for all $n$, and likewise $\symb P_n(d)=-1$ for all $n$, contrary to $\inf_u\inf_vJ(u,v)=1$.

For $j<\omega$ and $\tau\in\{-1,1\}^{j+1}$, let $b_\tau\in S$ agree with $\tau$ at $0,\dots,j$, take the value $1$ at $j+1$ and $-1$ beyond; a pattern $\sigma$ agrees with $-\tau$ at $0,\dots,j$ exactly when $\varphi(\sigma,b_\tau)\le2^{-(j+1)}$.
Since the values of $\varphi$ have a gap between $2^{-(j+1)}$ and $2^{-j}$, pointwise convergence of rows or of columns forces coordinatewise convergence of the patterns.
The maps sending a pattern to its row or column on $S$ are therefore continuous embeddings of $C$.
Since $S$ is dense in $C$, their compact images are the full spaces $X$ and $Y$ of local limits.
Under these identifications, the jointly continuous kernel $\varphi$ on $C\times C$ extends the kernel on $M$, gives equal iterated limits along all sequences and ultrafilters, and restricts to the generic value on $\Rx\times\Ry$.
\end{proof}

\begin{proposition}[Types that meet]\label{prop:meet}
There are a countable relational vocabulary, a countable fragment $\frag$, a countable structure $M$, a formula $\varphi$ that satisfies Grothendieck's double limit condition on all limits of types over $M$, and $(p,q)\in\Rx\times\Ry$ realized by a pair of elements of one elementary extension of $M$, such that every such pair $(c,d)$ satisfies $\varphi(c,d)\ne D(p,q)$.
\end{proposition}

\begin{proof}
For a pattern $\sigma$, let $\mathrm{fm}(\sigma)$ and $\mathrm{fp}(\sigma)$ in $\omega+1$ be the first places where $\sigma$ takes the values $-1$ and $1$, respectively.
Add a two-valued binary predicate symbol $\symb H$, let $E_n(u)$ be the finitary formula saying that $\symb P_i(u)=1$ for $i<n$ and $\symb P_n(u)=-1$, let $E'_n(v)$ say that $\symb P_i(v)=-1$ for $i<n$ and $\symb P_n(v)=1$, and let
\[
 \Theta(u,v)=\meet_{n<\omega}\bigl(E_n(u)\leftrightarrow E'_n(v)\bigr),
\]
with $\leftrightarrow$ the two-valued biconditional.
Thus $\Theta(\sigma,\tau)=1$ exactly when $\mathrm{fm}(\sigma)=\mathrm{fp}(\tau)$, both values $\infty$ included.
Let $\Sigma$ consist of the sentences saying that the $\symb P_n$ and $\symb H$ are two-valued and of $\inf_u\inf_v(\symb H(u,v)\leftrightarrow\Theta(u,v))$, let $\frag$ be the smallest fragment containing $\Sigma$, and let $\varphi=\symb H$.
A set of patterns becomes a model of $\Sigma$ with $\symb H(\sigma,\tau)=1$ exactly when $\mathrm{fm}(\sigma)=\mathrm{fp}(\tau)$.
Let $S$ be the countable set of eventually constant patterns that take both values, let $M$ be the structure on $S$, and let $N$ be the structure on $T=S\cup\{\mathbf 1,-\mathbf 1\}$.
On $S$ both invariants are finite, one of them is $0$, and each attains every finite value.

A substructure $M$ of $N$ is elementary if, for every formula $\psi(z,\bar w)$ of $\frag$ and every tuple $\bar m$ from $M$, the supremum of $\psi^N(z,\bar m)$ over $z\in N$ equals its supremum over $z\in M$; this is the Tarski--Vaught test, with the usual proof by induction on formulas.
In $M$ and in $N$ the formula $\Theta$ coincides with $\symb H$, so every formula of $\frag$ is equivalent there to a first-order formula in $\symb H$ and finitely many $\symb P_n$, say with $n<n_0$.
Two elements of $N$ take the same values at all these atomic formulas, against every element of $N$, exactly when they agree at $0,\dots,n_0-1$ and have the same invariants $\mathrm{fm}$ and $\mathrm{fp}$, since each value in $\omega+1$ is attained by each invariant on $T$; as the logic has no equality, the value of a formula depends only on these classes.
Given $\bar m$, choose a positive integer $K\ge n_0$ larger than the invariants of $\bar m$.
The exchange of the values $K$ and $\infty$ of both invariants is a bijection of the classes realized in $N$, preserves $\symb P_n$ for $n<n_0$ and $\symb H$, fixes the classes of $\bar m$, and sends the class of $\mathbf 1$ to that of the pattern $u_K\in S$ that equals $1$ before $K$ and $-1$ from $K$ on, and the class of $-\mathbf 1$ to that of the pattern $v_K=-u_K$.
Hence $\psi^N(\mathbf 1,\bar m)=\psi^N(u_K,\bar m)$ and $\psi^N(-\mathbf 1,\bar m)=\psi^N(v_K,\bar m)$, and $M$ is an elementary substructure of $N$.

The $\varphi$-type of an element $c$ of an elementary extension is determined by $\mathrm{fm}(c)\in\omega+1$, and convergence of such types is convergence of $\mathrm{fm}$ in $\omega+1$; likewise for $\varphi^*$-types and $\mathrm{fp}$.
Let $p$ be the type of $\mathbf 1$ and $q$ the $\varphi^*$-type of $-\mathbf 1$, both constant with value $-1$; the pair $(\mathbf 1,-\mathbf 1)$ realizes them in $N$.
Any pair $(c,d)$ realizing $(p,q)$ in an elementary extension, which satisfies $\Sigma$, has $\mathrm{fm}(c)=\mathrm{fp}(d)=\infty$, and therefore $\varphi(c,d)=\Theta(c,d)=1$.
For sequences in $S$ with $\mathrm{fm}(a_m)\to k$ and $\mathrm{fp}(b_n)\to l$ in $\omega+1$, both iterated limits of $\varphi(a_m,b_n)$ equal $1$ if $k=l$ is finite and $-1$ otherwise, since the invariants on $S$ are finite.
Grothendieck's double limit condition therefore holds on all limits, and $D(p,q)=-1$.
\end{proof}

In \cref{prop:meet}, the realized row and column spaces are each homeomorphic to $\omega+1$: all finite invariants occur in $M$, and the infinite invariants occur in $N$.
Thus all local limits are realized, and both local type spaces are compact.
The pairs $(u_K,v_K)$ approximate the two designated types and have value $1$, whereas $D(p,q)=-1$; hence $D$ is discontinuous at $(p,q)$.
Together with \cref{prop:nomeet}, this separates the double limit condition, compactness of local type spaces and realization of generic values.
Stationary finite approximations supply canonical generic values even where no free joint realization exists.

\section{Comparison with first-order local stability}\label{sec:conclusions}

For the reader versed in the first-order theory, we gather here what extends to $\LR$ and what is new to it.

The local stability theory of first-order logic extends as follows, with the realized types in place of all types.

\begingroup
\small
\renewcommand{\arraystretch}{1.3}
\begin{longtable}{@{}>{\raggedright\arraybackslash}p{0.16\textwidth}>{\raggedright\arraybackslash}p{0.3\textwidth}>{\raggedright\arraybackslash}p{0.46\textwidth}@{}}
\toprule
 & First-order logic & $\LR$ \\
\midrule
\endfirsthead
\toprule
 & First-order logic & $\LR$ \\
\midrule
\endhead
\midrule
\endfoot
\bottomrule
\endlastfoot
\textbf{Stability} & Exchange of iterated limits along all limits of types; equivalent to the absence of a ladder & Exchange along realized limits; equivalent to the absence of a ladder whose limits are realized (\cref{def:gdl,thm:ladder,thm:logic}) \\
\textbf{Extension to types} & Separately continuous, on the compact spaces of types & Unique on the realized types and continuous in each variable (\cref{thm:extension}); for relational vocabularies the pullback to Henkin types is jointly continuous on $(G_x\times H)\cup(H\times G_y)$ for dense $G_\delta$ sets $G_x,G_y\subseteq H$ (\cref{cor:henkin}); it need not extend to the compact spaces of all limits (\cref{ex:N}) \\
\textbf{Definability of types} & By uniform limits of finite combinations of instances & Explicit upper-limit definitions from any approximating sequence, continuous on the realized dual types and compatible with limits, with canonical values and no uniform separability assumption; equivalent to the generic double limit condition (\cref{thm:logic}) \\
\textbf{Beth's theorem} & Turns implicit definitions into explicit ones & The Lipschitz form of Beth's theorem when the realized types are few; the formula $\psi_c$ gives an explicit construction for individual types without this hypothesis (\cref{rem:beth}) \\
\textbf{Value at a new parameter} & Given by the defining scheme to the nonforking extension & The generic value $D$ (\cref{thm:limit,thm:logic}) \\
\textbf{Independence} & Stability is characterized by an abstract independence relation with the Harnik--Harrington axioms, which is then nonforking & Stationary finite approximations characterize stability and uniquely recover the generic value $D$, including for types with no joint realization or none with value $D$ (\cref{thm:independence,prop:freepairs,prop:nomeet,prop:meet}) \\
\textbf{Definable predicates} & The continuous functions on the compact space of types & When the realized types are few, the bounded Lipschitz functions for the uniform metric, and their uniform limits the bounded uniformly continuous functions; the generic definitions are those among them that are continuous for the topology of pointwise convergence and compatible with limits (\cref{prop:fewpredicates}) \\
\end{longtable}
\endgroup

When every limit of types is realized, as in first-order logic, the exchange condition yields continuous definitions on the compact type spaces and hence uniform approximation by finite combinations of instances (\cref{cor:classical}).
This recovers the classical passage from stability to definability of types.
Formulas with countable joins still have their greater expressive power, as \cref{ex:Nfo} illustrates.

The topological criterion characterizes the existence of a unique separately continuous extension on arbitrary admissible subsets of the compact spaces of row and column limits (\cref{thm:extension}).
Its scope includes the non-Borel spaces of realized types furnished by \cref{prop:analytic}.

What is new to $\LR$ begins in analysis.
For Tsirelson's and Schlumprecht's spaces, Casazza, Due\~nez and Iovino established first-order nondefinability from their approximants~\cite{CDI}.
A single infinitary formula defines these norms on the closed unit ball from their approximants, and also the norm of the space of Argyros and Haydon, on which every bounded operator is a scalar multiple of the identity plus a compact operator, and the norms of the higher-order Tsirelson spaces (\cref{prop:approximants,ex:AH}).

The definitions of stable realized types are explicit: the upper limit of any approximating sequence of instances gives the same canonical values on every realized dual type (\cref{thm:logic}).
This construction does not require separability for the uniform metric.
Definability by uniform limits of finite combinations of instances becomes a property of individual types, characterized exactly by continuous extension to all limits of the dual types (\cref{prop:finite}).
For relational vocabularies, Baire-generic Henkin types give a stronger approximation property without stability: their local types are uniformly approximable by individual rows (\cref{prop:genericrows}).
Under stability, this uniform approximation yields joint continuity against every Henkin partner for each Henkin type in a dense $G_\delta$ set on either side (\cref{cor:henkin}).

The count of types becomes richer in the same measure: over a countable model, where a stable first-order formula has few types, a formula that satisfies the generic double limit condition may have continuum many realized types at mutual distance $2$ (\cref{ex:manylogic}).
For relational vocabularies, the realized types are either few or contain a perfect set of types at mutual distances bounded below (\cref{prop:dichotomy,cor:henkin}), and definitions by finite combinations make them few (\cref{prop:few}).
The analytic presentation of the realized types is moreover exact: every analytic set of binary patterns containing all patterns that take the value $1$ at only finitely many coordinates occurs as the realized-type space of a stable formula (\cref{thm:henkin,prop:analytic}).

Stationary finite approximations give an axiomatic characterization of stability and uniquely determine the generic value (\cref{thm:independence}).
This value extends beyond elementary joint realization: even under the double limit condition on all local limits, individually realized types may never meet, or may meet only with a nongeneric value (\cref{prop:nomeet,prop:meet}).
The examples distinguish stability, compactness of local type spaces and joint realization; the approximation characterization supplies canonical values throughout.

Directions for further work are gathered in \cref{sec:problems}.

\section{Problems}\label{sec:problems}

Two implications of the first-order theory remain open in $\LR$.
Say, as in \cref{ex:Nfo}, that a realized $\varphi$-type $p$ over a countable model $M'$ has a \emph{continuous definition} if some formula $\theta$ of $\LR$ in the instances, with parameters from $M'$, satisfies $\theta(b)=p(b)$ for every $b\in M'_y$ and induces a continuous function on the realized $\varphi^*$-types over $M'$; no compatibility with limits is required.
In first-order logic, continuous definitions over every countable model give the double limit condition, by Shelah's theorem~\cite{Shelah}, its continuous form due to Ben Yaacov and Usvyatsov~\cite{BYU}, and \cref{prop:finite,prop:few}; in $\LR$ they do not suffice over a single model (\cref{ex:Nfo}).
Definability by finite combinations of instances makes the realized types few (\cref{prop:few}), but for abstract admissible limits the converse fails under the exchange condition: in \cref{ex:many} the exchange condition holds for every set of admissible limits of rows, and a countable such set may contain a point that is not eventually constant, which has no definition by finite combinations.

\begin{enumerate}
\item If, for every countable model $M'$ of the $\frag$-theory of $M$, every realized $\varphi$-type over $M'$ has a continuous definition, does $\varphi$ satisfy the generic double limit condition over every such model?
\item If $\varphi$ satisfies the generic double limit condition over $M$ and the realized $\varphi$-types are separable for the uniform metric $\delta_X$, is every realized $\varphi$-type over $M$ uniformly approximable on $M_y$ by finite combinations of instances, as in \cref{prop:finite}?
\end{enumerate}

The approximation characterization of \cref{thm:independence} is attached to a fixed model.
A theory over varying elementary bases would require compatibility conditions for the corresponding generic values and approximation relations.
The construction of \cref{prop:nomeet} shows that such a development must distinguish these compatibility conditions from the existence of joint realizations.

Three broader directions remain.
The realized types are analytic for relational vocabularies and need not be Borel (\cref{thm:henkin,prop:analytic}), and the hypotheses on the fragment that make them Borel or Polish remain to be found.
Over uncountable models the equivalence of conditions~(1), (3) and~(4) of Theorem~\ref{thm:B} persists, with ultrafilters on the sets of rows and of columns in place of sequences, but condition~(2) does not, since an ultrafilter limit of types need not be the limit of a sequence of rows; nor do nets give formulas of a countable fragment, and the counting of types may then depend on set-theoretic hypotheses, as the analogue of Feng's theorem for generalized Baire spaces does~\cite{SchlichtSziraki}.
Finally, Aubone and Iovino characterize the consistency of countable theories of $\LR$ by a model existence game~\cite{AIgame}, and a characterization of the generic double limit condition by strategies in the game would connect the game with stability.

\end{document}